\documentclass[11pt,reqno]{amsart}

\usepackage[T1]{fontenc}
\usepackage{lmodern}
\usepackage{microtype}
\usepackage{placeins}
\usepackage{float}

\usepackage{amsmath,amssymb,amsthm,mathtools}
\usepackage{booktabs}

\usepackage{graphicx}
\usepackage[
  backend=biber,
  style=alphabetic,
  sorting=none,
  maxbibnames=10,
  giveninits=true
]{biblatex}
\usepackage{xcolor}
\usepackage[
   colorlinks=true, linkcolor=blue!45!black, citecolor=blue!45!black,
  urlcolor=blue!45!black ]{hyperref}
\usepackage{orcidlink}

\numberwithin{equation}{section}

\newtheorem{theorem}{Theorem}[section]
\newtheorem{proposition}[theorem]{Proposition}
\newtheorem{lemma}[theorem]{Lemma}
\newtheorem{corollary}[theorem]{Corollary}

\theoremstyle{definition}
\newtheorem{definition}[theorem]{Definition}

\theoremstyle{remark}
\newtheorem{remark}[theorem]{Remark}
\theoremstyle{plain}
\newtheorem{mainthm}{Theorem}

\newcommand{\R}{\mathbb R}

\newcommand{\sci}[2]{#1\cdot 10^{#2}}
\newcommand{\osc}{\operatorname{osc}}
\newcommand{\KL}{\operatorname{KL}}

\title[When does BDRS converge?]{When does BDRS converge? Counterexamples and
convergence theorems for matrix scaling and optimal transport}
\author[Harrison Lemley]{Harrison Lemley\,\orcidlink{0009-0004-5016-2152}}
\address{Department of Mathematics, Purdue University, West Lafayette, IN 47907,
USA}
\email{hlemley@purdue.edu}
\email{hlemley@algebraity.com}
\thanks{This paper originated from the author's final class project for MA 574:
Convex Optimization at Purdue University in the Fall $2026$ semester.}
\date{December 9, 2026}


\begin{document}

\begin{abstract}
This paper builds on a recent line of research regarding the Bregman
Douglas--Rachford splitting method (BDRS) introduced by Ma, Xiao, and Zhao for
optimal transport by studying the question of its convergence as a
matrix scaling algorithm. On the side of failure to converge, positive real
matrices of shape $4\times3$ and $3\times4$ for which BDRS has an attracting
cycle are presented, having much smaller shapes than Ma's original $36\times6$
counterexample which is proved here to have a cycle which is a
saddle. A lemma lifts these counterexamples to any shape $m\times n$ with
$m,n\ge3$ and at least one greater than $3$, so that every such shape admits
an explicit counterexample and a positive-measure set of inputs for which BDRS
fails to converge. A $33\times6$ counterexample with largest cross-ratio less
than $2^{48}$, much smaller than that of Ma's counterexample, is
also presented. On the side
of convergence, the paper also proves convergence for all positive matrices with
at most $2$ rows or at most $2$ columns, and for any positive matrix with any
shape as long as its largest cross-ratio is at most $43$, improving on Ma's
$7+4\sqrt3\approx13.93$. These results were produced by
a team of four AI agents with distinct roles led by the author, followed by
additional follow-up sessions to extend and finish verifying the original
results, and the AI-assisted methodology is explained here in detail.
\end{abstract}

\maketitle

\section{Introduction}
\label{sec:intro}

The Bregman Douglas--Rachford splitting method (BDRS) was introduced by Ma,
Xiao, and Zhao in a preprint first posted in September $2025$ as an operator
splitting method for problems such as optimal transport
\cite{maxiaozhao2025bdrs}. Optimal transport is commonly approached with
Sinkhorn's algorithm \cite{cuturi2013sinkhorn,peyre2019computational}, but
Sinkhorn's algorithm solves only an entropy-regularized version of the problem,
and approximating the original problem requires a small regularization
parameter, which can make the algorithm numerically unstable
\cite{maxiaozhao2025bdrs} \cite[Section~$4.4$]{peyre2019computational}. BDRS was
designed to avoid this. It is applied directly to the unregularized problem with
a fixed positive step-size parameter, while keeping updates that are as simple
as those of Sinkhorn's algorithm \cite{maxiaozhao2025bdrs}. Its convergence has
recently been a subject of interest \cite{ma2026convergence,ma2026fail}. Since
the introduction of BDRS, related Bregman splitting methods for optimal
transport have also been studied by Hou and Toh \cite{houtoh2026}, Chin and
Schiffer have shown that BDRS for unregularized optimal transport can be written
as annealed Sinkhorn with momentum \cite{chinschiffer2026annealed}, and Xu and
Ma have developed practical GPU algorithms to compute BDRS \cite{xuma2026gpu}.

The simplest case of BDRS, in which the transport cost is zero, is an algorithm
for matrix scaling \cite{ma2026convergence}. It differs from Sinkhorn's
algorithm in only one respect, which is that each rescaling is applied to the
current iterate rather than to the original matrix. As a result, BDRS remembers
its previous step and behaves like a method with momentum. Matrix scaling is
therefore the simplest setting in which the convergence of BDRS can be studied,
and since it is the zero-cost case of optimal transport, any failure of BDRS for
matrix scaling is also a failure of BDRS for optimal transport. Even in this
setting, the convergence of BDRS remained open for some time after it was
introduced.

In May $2026$, Ma gave the first non-trivial convergence result for BDRS,
proving that it converges whenever the cross-ratios of the matrix $M$ satisfy
\[
\frac{M_{ij}M_{i'j'}}{M_{ij'}M_{i'j}} < 7+4\sqrt3\approx 13.93
\]
for all row indices $i,i'$ and column indices $j,j'$
\cite{ma2026convergence}. As Section~\ref{sec:background} explains, this
condition comes from an argument that discards the direction of each step, so
there is no reason to expect it to be sharp, and the question of whether BDRS
converges for every positive matrix remained open. In September $2026$, Ma
answered this question in the negative \cite{ma2026fail}. He constructed a
positive $36\times 6$ matrix with integer entries, together with rational
marginals and a starting vector, for which the BDRS iterates repeat with period
$6$ and never converge, and he verified the cycle in exact rational arithmetic
and proved by induction that it continues indefinitely. He also lifted the
example to an instance of unregularized optimal transport with a nonzero cost,
which shows that such failures are not confined to the zero-cost case. The
construction uses blocks of rows that make the Sinkhorn map commute with a
rotation of the columns, so that the cycle advances by one column at each step
and its period equals the number of columns. This ties the size of the example
to the period of its cycle, and it makes the construction unsuited to finding
small counterexamples. Ma's counterexample is proved in the present paper to be
a saddle (Proposition~\ref{prop:ma-saddle}).

Between these two results, it is unknown which shapes of matrix admit a
counterexample, how large the cross-ratios of a counterexample must be, and
whether failure can occur on more than a fragile set of inputs. This paper
addresses all three questions. On the side of failure to converge,
Section~\ref{sec:counterexample} presents positive $4\times3$ and $3\times4$
matrices, together with marginals and starting vectors, for which BDRS has a
cycle that attracts nearby orbits, certified by interval arithmetic and formally
verified in Lean. The largest cross-ratio of the $4\times3$ counterexample lies
between $2^{157}$ and $2^{158}$, which is larger than the largest cross-ratio
$2^{68}$ of Ma's matrix, but its shape is much smaller, its period of $22$ is
not tied to its number of columns, and its oscillation changes the row sums of
the iterates by as much as $0.324$ in the $\ell^1$ norm. The $3\times4$
counterexample has a much larger period and largest cross-ratio and is discussed
in Section~\ref{sec:counterexample}. An attracting $33\times6$ counterexample is
also presented
there with every
cross-ratio below $2^{48}$, much smaller than the largest cross-ratio of Ma's
counterexample in \cite{ma2026fail}. These counterexamples are then extended to
every larger shape while
preserving their largest cross-ratios and the attraction of their cycles, and
since an attracting cycle persists when the data are perturbed, the failure
occurs on an open set of data. To state this precisely, for positive integers
$m$ and $n$, let $\mathcal D_{m,n}$ denote the set of data $(M,r,c,v^{-1})$ in
which $M\in\R^{m\times n}$ has positive entries, $r\in\R^m$ and $c\in\R^n$ have
positive entries that each sum to $1$, and $v^{-1}\in\R^n$ has positive entries.

\begin{mainthm}
\label{thm:A}
Let $m\ge3$ and $n\ge3$ with $(m,n) \neq (3,3)$. There is a nonempty open subset
$U\subseteq\mathcal D_{m,n}$ such that, for every element of $U$, the
BDRS
iterates $X^k$ do not
converge. In particular, the data for which BDRS fails to converge form a
set of positive measure in $\mathcal D_{m,n}$.
\end{mainthm}

On the side of convergence, Section~\ref{sec:convergence} proves that zero-cost
BDRS converges for every positive matrix with $2$ columns, and it describes a
proof, formalized in Lean, that it converges for every positive matrix with $2$
rows. It also proves that BDRS converges for every positive matrix of any shape
whose largest cross-ratio is at most $43$, improving the bound $7+4\sqrt3\approx
13.93$ of Ma \cite{ma2026convergence}. This proof keeps the recurrence on which
Ma's argument is based, but it replaces the triangle inequality by a
finite-distance form of Birkhoff's theorem, and it replaces the contraction
estimate by an energy that decreases along the iteration, in the spirit of the
proof for $2$ columns. Together, these results give the following theorem.

\begin{mainthm}
\label{thm:B}
Let $(M,r,c,v^{-1})\in\mathcal D_{m,n}$. If $m\le2$, if $n\le2$, or if the
largest cross-ratio of $M$ is at most $43$, then the BDRS iterates $X^k$
converge to $\operatorname{diag}(a)\,M\operatorname{diag}(b)$ for some
vectors $a$ and $b$ with positive entries, and this limit has row sums $r$
and column sums $c$.
\end{mainthm}

\begin{figure}[H]
    \centering
    \includegraphics[width=0.5\linewidth]{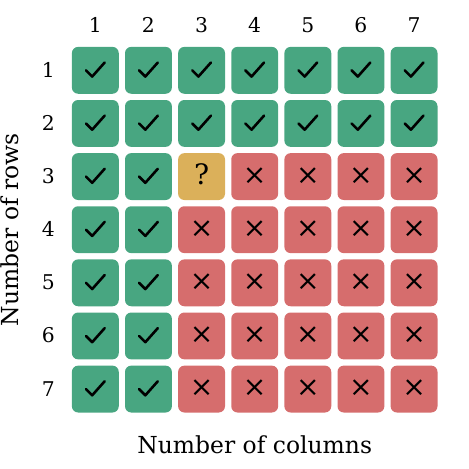}
    \caption{The BDRS frontier, including the shapes for which convergence may
    fail, those for which it is proved, and those for which universal
    convergence is  still unknown.}
    \label{fig:table}
\end{figure}

Together, Theorems~\ref{thm:A} and~\ref{thm:B} show that BDRS always converges
for matrices with $2$ rows or $2$ columns and can fail for $m\times n$ matrices
with $m,n\ge3$ and $(m,n)\neq(3,3)$. The only remaining shape without a proof of
convergence or a counterexample is $3\times3$, and Figure~\ref{fig:table}
summarizes this picture.

The main results of this paper were produced by a team of AI agents with
distinct roles, working under the direction of the author, and were refined in a
few follow-up sessions led by the author while the paper was being written. The
motivation behind this model came from the author's past research endeavors, in
which he led a team of four AI agents with the same roles to produce novel
tensor rank results \cite{WanChan}. This original AI-based method was adapted to
the BDRS convergence problem and is explained in detail here.
Section~\ref{sec:methodology} describes the structure of the AI agent team and
the methodology behind it and the standard of evidence that every result had to
meet.

The rest of the paper is organized as follows. Section~\ref{sec:background}
defines matrix scaling, Sinkhorn's algorithm, and BDRS, and it recalls the
recurrence on which both Ma's argument and the convergence proofs of this paper
are based. Section~\ref{sec:methodology} describes the agent team,
Section~\ref{sec:counterexample} presents the $4\times3$, $3\times4$, and
$33\times6$ counterexamples and proves Theorem~\ref{thm:A},
Section~\ref{sec:convergence} proves the convergence results and
Theorem~\ref{thm:B}, Section~\ref{sec:outlook} describes the current state of
the problem, and Section~\ref{sec:disclosures} contains the author's statements
and disclosures.

\section{Matrix scaling, Sinkhorn's algorithm, and the Bregman Douglas--Rachford
splitting method}
\label{sec:background}

Let $M \in \R^{m\times n}$ be a matrix with positive entries. Given vectors
$r \in \R^m$ and $c \in \R^n$ with positive entries for which
\[
\sum_{i=1}^{m} r_i = \sum_{j=1}^{n} c_j = 1\,,
\]
the problem of matrix scaling asks for diagonal matrices $D_1$ and $D_2$ with
positive diagonal entries such that
\[
\sum_{j=1}^{n} (D_1MD_2)_{ij} = r_i\,,\qquad \sum_{i=1}^{m} (D_1MD_2)_{ij} = c_j
\]
for each $1 \le i \le m$ and $1 \le j \le n$. Such matrices always exist, and
the scaled matrix $D_1MD_2$ is unique
\cite{sinkhorn1964,menon1968,idel2016review}.

A standard method of finding such matrices is Sinkhorn's algorithm
\cite{sinkhorn1964,sinkhornknopp1967}. Taking operations between vectors
componentwise and starting from a vector $v^{-1} \in \R^n$ with positive
entries, the algorithm alternately rescales the rows of $M$ to have sums $r$ and
the columns of $M$ to have sums $c$ by computing
\[
u^k := \frac{r}{Mv^{k-1}}\,,\qquad
v^k := \frac{c}{M^\top u^k}\,,\qquad
X^{k+1} := \operatorname{diag}(u^k)\,M\operatorname{diag}(v^k)
\]
for each $k \ge 0$. Since only $v^k$ is carried from one step to the next, the
algorithm can be written as $v^k = S(v^{k-1})$, where
\[
S(z) := \frac{c}{M^\top\bigl(r/(Mz)\bigr)}
\]
is the Sinkhorn map.

Sinkhorn's algorithm is known to converge for every positive $M$
\cite{sinkhornknopp1967,franklinlorenz1989}. This is because $S$ is a
contraction in Hilbert's projective metric \cite{hilbert1895}
\[
d_H(x,y) := \log\frac{\max_i x_i/y_i}{\min_i x_i/y_i}\,,
\]
which measures the distance between positive vectors while ignoring overall
scale. By Birkhoff's theorem \cite{birkhoff1957,bushell1973,franklinlorenz1989},
\[
d_H\bigl(S(x),S(y)\bigr) \le \tau(M)^2\, d_H(x,y)\,,\qquad
\tau(M) := \tanh\bigl(\Delta(M)/4\bigr) < 1\,,
\]
where
\[
\Delta(M) := \log\max_{i,i',j,j'}
\frac{M_{ij}M_{i'j'}}{M_{ij'}M_{i'j}}\,.
\]
The vectors $v^k$ therefore converge,
up to scale, to a fixed point of $S$, and the matrices $X^k$ converge to the
scaled matrix $D_1MD_2$.

Operator splitting methods solve problems written as
\[
0 \in A(x) + B(x)
\]
for maximal monotone operators $A$ and $B$ by using the resolvents of $A$ and
$B$ separately rather than the resolvent of their sum, and the Douglas--Rachford
method does so by alternating these two resolvents with a reflection step in
between \cite{douglasrachford1956,lionsmercier1979}. BDRS replaces the Euclidean
geometry of the Douglas--Rachford method by a Bregman distance
\cite{maxiaozhao2025bdrs,bregman1967}. For a given cost matrix $C$, the optimal
transport problem is to minimize $\langle C,X\rangle$ over matrices $X\ge 0$
with row sums $r$ and column sums $c$. With the entropy
\[
h(X) := \sum_{i,j} X_{ij}(\log X_{ij} - 1)\,,
\]
the two resolvents become rescalings of the rows and of the columns of a
positive matrix, and when the transport cost is zero, BDRS becomes the matrix
scaling algorithm \cite{ma2026convergence}
\[
u^k := \frac{r}{X^k v^{k-1}}\,,\qquad
v^k := \frac{c}{(X^k)^\top u^k}\,,\qquad
X^{k+1} := \operatorname{diag}(u^k)\,X^k\operatorname{diag}(v^k)\,,
\]
with $X^0 := M$ and a starting vector $v^{-1}$ with positive entries. This
differs from Sinkhorn's algorithm only in that each rescaling is applied to the
current iterate $X^k$ rather than to $M$, and as a result BDRS remembers its
previous step. For optimal transport with a nonzero cost, this memory is the
purpose of the method. Sinkhorn's algorithm applied to optimal transport scales
the fixed matrix $e^{-C/\eta}$ for a regularization parameter $\eta>0$
\cite{cuturi2013sinkhorn}, and it therefore solves the entropy-regularized
problem, while each step of BDRS is a regularized step centered at the current
iterate, which is intended to let the iterates approach a solution of the
unregularized problem without sending $\eta$ to $0$ \cite{maxiaozhao2025bdrs}.
For matrix scaling the memory serves no such purpose, but matrix scaling is the
simplest setting in which its effect on convergence can be studied.

This memory can be made explicit. Following Ma \cite{ma2026convergence}, define
the cumulative scaling vectors
\[
p^k := u^{k-1}u^{k-2}\cdots u^0\,,\qquad
q^k := v^{k-1}v^{k-2}\cdots v^0
\]
for $k \ge 1$, with $p^0$ and $q^0$ equal to the all-ones vectors, so that
\[
X^k = \operatorname{diag}(p^k)\,M\operatorname{diag}(q^k)\,.
\]
Setting $q^{-1} := \mathbf 1/v^{-1}$, so that $v^{k-1} = q^k/q^{k-1}$ for every
$k\ge 0$, and writing
\[
z^k := \frac{(q^k)^2}{q^{k-1}}\,,
\]
the update formulas of BDRS give
\[
p^{k+1} = \frac{r}{Mz^k}\,,\qquad
q^{k+1} = S(z^k) = S\!\left(\frac{(q^k)^2}{q^{k-1}}\right)
\qquad\text{for } k \ge 0\,.
\]
Each step of BDRS is therefore a Sinkhorn step applied not to the current
scaling $q^k$ but to the extrapolated point $z^k$, which in logarithmic
coordinates is $2\log q^k - \log q^{k-1}$. This extrapolation is the reflection
step of the Douglas--Rachford method
\cite{maxiaozhao2025bdrs,ma2026convergence}, and it is what makes the
convergence of BDRS difficult to analyze, since a method with momentum can
overshoot its target indefinitely rather than settle.

The convergence theorem of Ma \cite[Theorem~$4.1$]{ma2026convergence} stated in
the introduction follows from this recurrence. Put $\kappa := \tau(M)^2$. His
condition is
\[
\kappa < \frac13\,,
\]
which is equivalent to $\Delta(M) < 4\operatorname{artanh}(1/\sqrt3)$, or to
every cross-ratio of $M$ being below $7+4\sqrt3$. If $q^*$ is a fixed point of
$S$ and
\[
e_k := d_H(q^k,q^*)\,,
\]
then the extrapolated point $z^k$ is at distance at most $2e_k+e_{k-1}$ from
$q^*$, and one Sinkhorn step contracts this distance by $\kappa$, so that
\[
e_{k+1} \le \kappa\,(2e_k + e_{k-1})\,.
\]
This recurrence forces $e_k\to0$ when $3\kappa<1$. Since the argument rests on
the triangle inequality and discards all information about the direction of
each step, there is no reason to expect the condition to be sharp, and
Theorem~\ref{thm:B} shows that it is not.

\section{Methodology: an AI agent team for BDRS}
\label{sec:methodology}

The main results of this paper were produced by a team of four AI agents running
GPT-6.1 Sol on the max reasoning setting through Codex, each with a different
role, working under the direction of the author for about two full days. This
team was also occasionally supplemented by Claude Fable 5.2 through Claude Code,
which explored ideas in parallel and supplied input when prompted by the author.
The whole project went from reading Ma's May and September papers
\cite{ma2026convergence,ma2026fail} including the known $36\times6$
counterexample to finding the $5\times4$ counterexample and proving the
$m\times2$ and $2\times n$ convergence theorems of Section~\ref{sec:convergence}
in approximately $48$ hours of work. The $4\times3$ counterexample and the
mechanism behind the $3\times4$ counterexamples were discovered later by GPT-6.2
Sol under the author's direction when he attempted to close the frontier in
Figure~\ref{fig:table}, with the $3\times4$ counterexample formalized in Lean by
Claude Opus 5.5, and convergence when the cross-ratio is at most $43$ was proved
by GPT-6.2 Sol at this time as well, as the author had not thought to pursue
this direction until he began writing the paper.

This section explains the composition of the four-agent team, the timeline of
the search and order in which the results were discovered, the standards of
evidence applied to the team's results, and finally the role of the human author
in the process.

\subsection{Four agents, four distinct roles}
The AI agent team that produced these results had four distinct roles: owning
and operating computational searches, proving new analytic results that could
make ruling out or producing counterexamples easier, formalizing results in Lean
\cite{demoura2021lean4,mathlib2020}, and reviewing the literature for results
that might be useful to the team. The motivation behind this model came from the
author's past research project, WAN-CHAN \cite{WanChan}, in which he led a team
of four AI agents with the same roles to produce novel tensor rank results
\cite{WanChan}. This original AI-based method was adapted to the BDRS
convergence problem and is explained in detail here.

Agent~$1$ was responsible for the computational search for counterexamples to
the convergence of BDRS. It searched primarily by numerical continuation in
high-precision arithmetic using mpmath \cite{mpmath}, following a candidate
cycle as the matrix was changed step by step, and then it used interval
arithmetic with directed rounding and the Krawczyk operator
\cite{krawczyk1969,moore1977} to prove that an exact periodic orbit existed near
each candidate. It also ran SMT (satisfiability modulo theories) solvers,
chiefly Z3 \cite{demoura2008z3}, which searched directly for periodic orbits and
settled smaller feasibility questions exactly, with as many as $36$ solver
processes running in parallel at the peak of the search. The original idea was
that this agent would produce the best counterexamples through its computational
workflow, and for most of the search this was the case, as it reduced the known
counterexamples from $24\times 6$ to $7\times 6$ and $8\times 5$; however, not
every SMT search returned an answer, and the step below $5$ columns came instead
from the additional fifth agent described at the end of this subsection.

Agent~$2$ was responsible for proving new analytic results, either in order to
improve the searches run by Agent~$1$ or to establish convergence directly. Each
of its proofs had to be written in full and audited by another agent before it
could be used. Agent~$2$ also wrote, together with Agent~$1$, the $2\times n$
convergence proof sketched later in this paper, while the $m\times 2$ proof
presented here came from an earlier session and was then formalized by the team.

Agent~$3$ was responsible for formalizing the team's analytic results in Lean
and for writing, for each formal theorem, a report explaining why its statement
matches the claim that it supports. This was the bottleneck of the analytic side
of the project, but it also ensured that no convergence claim was accepted on
the strength of an informal argument alone. Each formal proof was then rebuilt
from scratch by Agent~$1$, which gave a second check that was independent of
Agent~$3$.

Agent~$4$ was responsible for searching the literature for results that would be
useful to the team and for auditing the work of the other agents. In practice,
auditing took up most of its effort. Its literature work kept the team current
on recent papers on BDRS and collected about forty references, mostly on
difference equations and twist maps relevant to the two-row problem, but none
of these references ended up being used in the final proofs. The most valuable
thing produced by Agent~$4$ was independent verification, which included
checking that the statements of Lean theorems matched their intended claims and
independently reconstructing certificate data, such as the high-precision
tables on which the formal proof of the $7\times 5$ counterexample depends.

Finally, a fifth agent, Claude Fable 5.2 run through Claude Code, served as an
independent outside source of ideas at three points in the project. It was not
bound by the team's protocol, and each time it began from a single prompt from
the author. It could read the team's files without modifying them and kept its
own timestamped record beside the team's logs \cite{matrixbdrs}. It was
responsible for suggesting approaches that were absent from the team's work, and
later it also became responsible for the search for smaller counterexamples,
which the author assigned to it once its first results arrived.

\subsection{The standard of evidence}
Every claim made by the team was assigned one of four levels of evidence, and
only the last three were treated as results. The weakest level was numerical
guidance, which could suggest where to look but never established anything on
its own, and no conclusion was ever drawn from double-precision arithmetic. The
second level was an interval certificate, which uses interval arithmetic with
directed rounding to prove that an exact periodic orbit exists in a small box
around a numerical candidate and that the phases of the orbit are distinct
\cite{krawczyk1969,moore1977}. The third level was an analytic proof written out
in full and audited by an agent other than its author, and the fourth was a Lean
proof, accompanied by a report explaining why its statement matches the claim
and rebuilt from scratch by an agent other than the one that wrote it. In this
paper, the existence and attraction of the $4\times 3$, $3\times4$, and
$33\times6$ counterexamples and their extension to an open set of data of every
larger shape, the saddle property of Ma's counterexample, and the convergence
theorems for $m\times 2$ and $2\times n$ matrices and for matrices with largest
cross-ratio at most $43$ all have formal proofs in Lean \cite{matrixbdrs}. The
follow-up sessions described at the end of Section~\ref{subsec:found} were held
to the same standard. Throughout the rest of this paper, a result described as
verified has reached at least the second level, and the level of each result is
stated where it is presented.

\subsection{How the results were found}
\label{subsec:found}
The search lasted about $48$ hours and began by verifying the results of an
earlier session, in which Ma's $36\times 6$ counterexample \cite{ma2026fail} was
checked independently in exact arithmetic and in Lean, convergence was proved
for all $2\times 2$ matrices, and that argument was extended to all $m\times 2$
matrices. Within its first hour, the four-agent team completed the Lean proof of
the $m\times 2$ theorem and certified a $24\times 6$ counterexample. At the
author's suggestion, it then searched at row counts that are multiples of $6$
and found an $18\times 6$ counterexample, which it reduced by deleting rows one
at a time to $12\times 6$ and then to $7\times 6$. Merging columns in the same
way brought the team to $5$ columns, first at $12\times 5$ and then at $8\times
5$. At the same time, large SMT searches for periodic orbits of $3\times 3$ and
$2\times n$ matrices ran for hours without returning an answer. In the afternoon
of the second day, the fifth agent found the first $7\times 5$ candidates, which
the team certified and formalized within an hour, and it then reduced the
example to $5\times 4$ and found the attracting cycles. The team proved the
$2\times n$ theorem that same evening. A $33\times6$ counterexample with an
attracting cycle and largest cross-ratio less than $2^{48}$ was also certified
by the fifth agent that evening, and it was later formalized in Lean
(Proposition~\ref{prop:33x6}).

The most important source of progress was the combination of an outside view
with a shared standard of evidence. The team had reached $5$ columns using
methods that its own analysis showed could not explain failures with fewer
columns, and the idea that broke this plateau came from an agent working
outside the team's line of thought. Because that agent's candidates were
checked with the team's own certifier, they could be absorbed almost
immediately, and the $7\times 5$ example went from a numerical candidate to a
Lean proof in under an hour. The author's interventions also mattered, even
when the hypothesis behind them turned out to be wrong. The suggestion to
search at multiples of $6$ was based on a pattern that proved inessential, but
the $18\times 6$ example it produced was the starting point for the row
deletions that followed. Independent checking kept the team's claims honest,
since no result was accepted on the word of the agent that produced it, and
several plausible energy arguments for the two-row problem were refuted by
certified computations rather than accepted.

After the $48$-hour session, while this paper was being written, the author ran
a small number of follow-up sessions with GPT-6.2 Sol, which were held to the
same standard of evidence. Prompts from the author in these sessions reduced the
counterexample from $5\times 4$ to the $4\times 3$ example of
Section~\ref{sec:counterexample} and lowered its largest cross-ratio from
$2^{1135.5}$ to below $2^{158}$. The cross-ratio bound of
Section~\ref{subsec:cr43} was not a goal of the original team, and the author
proposed it while writing. The follow-up sessions proved this bound and the
saddle property of Ma's counterexample and formalized both in Lean. The same
model later discovered the mechanism for constructing the $3\times4$
counterexample, which was then formalized in Lean by Claude Opus 5.5.

\subsection{The role of the author}
The author checked in with the agents continuously throughout the project, with
about $25$ recorded prompts on the second day alone, roughly $14$ to the team
and $11$ to Claude. A few of these were questions about the state of the work,
and the rest gave direction to the team. The author set the original research
goal and the first shapes to be searched, and suggested several of the team's
directions, including the search at multiples of $6$, the dedicated SMT search
for $3\times 3$ counterexamples, and the extension of the $m\times 2$ theorem to
$2\times n$ matrices. The author also decided when the team would benefit from
outside input, brought in the outside Claude agent at those points, and, once
the first $5\times 4$ results arrived, divided the work so that it searched for
counterexamples while the team worked on convergence for small shapes. After the
$48$-hour four-agent run, the author also directed the follow-up sessions
described in Section~\ref{subsec:found} and chose to pursue the cross-ratio
bound of Section~\ref{subsec:cr43}. Finally, the author decided when a result
could be believed and the work could move on, for example by allowing the
$7\times 5$ counterexample proposed by Claude to be recorded only after its Lean
proof had been rebuilt from scratch. Of course the author was also responsible
for digesting the results and deciding how to present them, for instance by
organizing and writing this paper.

\section{Counterexamples to convergence}
\label{sec:counterexample}

This section presents positive $4\times3$ and $3\times4$ matrices for which BDRS
fails to converge, together with marginals and starting vectors for each. Unlike
the
counterexample of Ma \cite{ma2026fail}, whose cycle is a saddle by
Proposition~\ref{prop:ma-saddle}, the cycles in these examples attract nearby
orbits, so the failure persists when the data are perturbed. The section then
extends these examples to every shape with at least $3$ rows and $3$ columns
other than $3\times3$, proves Theorem~\ref{thm:A}, and concludes with a
$33\times6$ counterexample whose largest cross-ratio is more than $2^{20}$ times
smaller than that of Ma's matrix \cite{ma2026fail}.

Throughout this section, the state of BDRS is described in normalized
logarithmic coordinates. Let $P_0x$ denote the vector $x$ shifted so that its
entries have mean zero, and write
\[
N(y) := \log S(e^y)\quad(y\in\R^n)\,,\qquad
x^k := P_0\log q^k\quad(k\ge-1)\,.
\]
Since $S(tz) = tS(z)$ for every $t>0$, the recurrence
$q^{k+1} = S\bigl((q^k)^2/q^{k-1}\bigr)$ of Section~\ref{sec:background} becomes
\[
s^{k+1} = G(s^k)\,,\qquad
s^k := (x^{k-1},x^k)\,,\qquad
G(a,b) := \bigl(b,\,P_0N(2b-a)\bigr)
\]
for $k\ge 0$, where $G$ maps the space $W$ of pairs $(a,b)$ of vectors in
$\R^n$ with mean zero into itself. Moreover, $X^{k+1} = \Phi(z^k)$ for every
$k\ge0$, where
\[
\Phi(z) := \operatorname{diag}\Bigl(\frac{r}{Mz}\Bigr)\,
M\operatorname{diag}\bigl(S(z)\bigr)
\]
is unchanged when $z$ is multiplied by a positive scalar and $z^k$ is a
positive multiple of $\exp(2b-a)$ for $(a,b) = s^k$, so the iterate $X^{k+1}$
is a continuous function of the state $s^k$. A \emph{cycle} of period $p$ is a
state $s^*$ with $G^p(s^*) = s^*$. Its \emph{phases} are the matrices
\[
\Phi\bigl(\exp(2b-a)\bigr)\,,\qquad
(a,b) = G^i(s^*)\,,\quad 0\le i<p\,,
\]
and its \emph{multipliers} are the eigenvalues of the derivative of $G^p$
at $s^*$.

\subsection{The \texorpdfstring{$4\times3$}{4x3} counterexample}
\label{subsec:4x3}

\begin{theorem}[Lean-verified]
\label{thm:4x3}
There are a positive $4\times 3$ matrix $M$, vectors $r\in\R^4$ and $c\in\R^3$
with positive entries that each sum to $1$, and a starting vector
$v^{-1}\in\R^3$ with positive entries, approximately as in \eqref{eq:4x3-M}
and \eqref{eq:4x3-rcv}, with the following properties. The largest cross-ratio
$\Gamma$ of $M$ satisfies
\[
2^{157}<\Gamma<2^{158}\,.
\]
From the first update on, the BDRS
states $s^k$ and iterates $X^k$ are periodic with least period $22$, and the
$22$ phases of the cycle are distinct. Every multiplier of the cycle has
modulus less than $0.891$.
\end{theorem}

The matrix and vectors of Theorem~\ref{thm:4x3} are, to three significant
figures and with the rows of $M$ scaled to have largest entry $1$,
\begin{equation}
\label{eq:4x3-M}
M \approx
\begin{bmatrix}
\sci{1.10}{-34} & \sci{1.59}{-27} & 1.00 \\
\sci{2.25}{-42} & \sci{8.23}{-10} & 1.00 \\
\sci{1.01}{-42} & 1.00 & \sci{1.11}{-8} \\
1.00 & \sci{3.08}{-6} & \sci{1.38}{-6}
\end{bmatrix},
\end{equation}
\begin{equation}
\label{eq:4x3-rcv}
r \approx
\begin{bmatrix}
0.0232 \\ 0.193 \\ 0.784 \\ \sci{3.06}{-5}
\end{bmatrix},
\qquad
\begin{aligned}
c &\approx \bigl(\sci{2.41}{-4},\ 0.815,\ 0.185\bigr),\\
v^{-1} &\approx \bigl(2.46,\ 0.0189,\ 1\bigr).
\end{aligned}
\end{equation}
The exact data, which consist of a kernel with rational entries and the
certified enclosure of the periodic point, are given in
\href{https://github.com/algebraity/matrix-bdrs}{the repository}
\cite{matrixbdrs}.

The proof of Theorem~\ref{thm:4x3} is computer-assisted and is not presented
here in a human-readable form. The exact matrix is built from a kernel $K$ with
rational entries, and interval arithmetic at $210$ digits with directed
rounding \cite{krawczyk1969,moore1977,mpmath} proves that a period-$22$ point
of the reduced BDRS map exists in a box of relative radius $10^{-30}$ and that
its $22$ phases are distinct. A general realization lemma, which is proved in
Lean, then turns this point into the matrix $M$ and starting vector $v^{-1}$ of
an actual BDRS run. A second computation, which uses an exact rational change
of coordinates, bounds the norm of the derivative of the $22$-step return map
in these coordinates by $0.8901$, and the corresponding formal proof in Lean
shows that a neighbourhood of the cycle is mapped into itself by this map with
Lipschitz constant $0.891$, which bounds every multiplier by $0.891$. The formal
proof also shows that a ball of radius $10^{-10}$ around the cycle in these
coordinates lies in its basin of attraction. These results are formalized in
Lean, in the namespace \texttt{BDRS.ReducedFourThree}, as the theorems
\texttt{four\_by\_three\_period\_twenty\_two\_counterexample} and
\texttt{attracting\_twenty\_two\_cycle} \cite{matrixbdrs}.
Since the period exceeds the number of columns, the cycle cannot come from the
rotating construction of Ma \cite{ma2026fail}. The oscillation of the cycle is
also large: over its $22$ phases, the row sums of the iterates differ from $r$
by between $0.055$ and $0.324$ in the $\ell^1$ norm. The example still has a
clear limitation, which is that its largest cross-ratio is far above the bound
$43$ of Theorem~\ref{thm:B}, and it is also larger than the largest
cross-ratio of Ma's matrix, which is exactly $2^{68}$.

The cycle of Ma's counterexample behaves very differently.

\begin{proposition}[Lean-verified]
\label{prop:ma-saddle}
For the $36\times 6$ counterexample of
Ma \cite{ma2026fail}, the BDRS states
are periodic with period $6$ from the first update on, and the
multipliers of the cycle include a real number greater than $2$
and a real number in $(0,10^{-8})$.
\end{proposition}

The proof uses the symmetry of Ma's construction, under which the $6$-step
return map is the sixth power of a single map that combines one BDRS step with
a rotation of the columns, and it locates real multipliers through sign changes
of an explicit determinant computed in exact rational arithmetic. It is
formalized in Lean as the theorem
\texttt{BDRS.Ma36.ma36\_cycle\_is\_saddle}
\cite{matrixbdrs}.

Numerically, $5$
of the $10$ multipliers have modulus greater than $1$, the largest of which has
modulus about $3.315$, and this corresponds to growth by a factor of about
$1.22$ per step, which matches the rate at which rounding errors grow in
high-precision runs of Ma's example. An orbit that starts near the cycle of
Ma's counterexample therefore generally moves away from it, while every orbit
that starts close enough to the cycle of Theorem~\ref{thm:4x3} is drawn into
it.

\subsection{The \texorpdfstring{$3\times4$}{3x4} counterexample}
\label{subsec:3x4}

With $3$ rows, BDRS fails in a very different way. Let $p := 10^{40}$, and let
$h>0$ be the rational number fixed in the repository \cite{matrixbdrs}, with
$h\approx\sci{4.68}{-40}$. The counterexample is built from the $3\times4$
matrix
\begin{equation}
\label{eq:3x4-K}
K :=
\begin{bmatrix}
1 & \varepsilon & \varepsilon & 1\\
\varepsilon & 1 & \varepsilon & 1\\
\varepsilon & \varepsilon & 1 & 1
\end{bmatrix},\qquad
\varepsilon := e^{-50000/h}\,,
\end{equation}
and from marginals of the form
\begin{equation}
\label{eq:3x4-rc}
\begin{gathered}
r \approx \bigl(0.0751,\ 0.00798,\ 0.917\bigr)\,,\qquad
b \approx \bigl(0.512,\ 0.0529,\ 0.435\bigr)\,,\\
c := \bigl(r_1 - hb_1,\ r_2 - hb_2,\ r_3 - hb_3,\ h\bigr)\,,
\end{gathered}
\end{equation}
where $r$ and $b$ have exact rational entries that each sum to $1$. The fourth
column therefore carries the tiny mass $h$.

\begin{theorem}[Lean-verified]
\label{thm:3x4}
There are a positive diagonal matrix $D$ and a starting vector
$v^{-1}\in\R^4$ with positive entries such that the data
$(KD,r,c,v^{-1})$, with $K$, $r$, and $c$ as in \eqref{eq:3x4-K} and
\eqref{eq:3x4-rc}, have the following properties. From the first update on,
the BDRS iterates $X^k$ are periodic with least period $p = 10^{40}$, and they
do not converge. The states of the run lie on a cycle whose phases are not all
equal and whose multipliers all have modulus at most $1-\sci{1.38}{-35}$. The
largest cross-ratio of $KD$ is
\[
e^{100000/h} \approx 2^{\sci{3.08}{44}}\,.
\]
\end{theorem}

The proof of Theorem~\ref{thm:3x4} is computer-assisted, and every step of it
is checked by the Lean kernel without native code. A period of $10^{40}$ cannot
be followed one step at a time, so the certificate follows the orbit through
long stretches, of up to $\sci{4}{39}$ steps, on which the state moves
slowly and predictably, with proved bounds on the error of each stretch, and
through the short crossings between them step by step. The least period
follows because $p = 2^{40}5^{40}$ and the orbit is certified to differ from
its starting point after $p/2$ and after $p/5$ steps. A contraction argument in
an exact rational frame then gives the bound on the multipliers and an
explicit basin of attraction around the cycle. These results are formalized in
Lean, in the namespace \texttt{BDRS.A34}, as the theorems
\texttt{three\_by\_four\_attracting\_cycle} and
\texttt{three\_by\_four\_attracting\_counterexample} \cite{matrixbdrs}. The
least period shows that the phases of the cycle are not all equal, but it is
not known whether they are distinct.

This counterexample is extreme in every respect. Its largest cross-ratio is
too large for its entries to be represented in floating-point arithmetic, and
its cycle attracts so weakly that one return to the cycle, which takes
$10^{40}$ steps, shrinks perturbations by a factor of only about
$1-\sci{1.39}{-35}$. The construction suggests why. Because the fourth column
carries mass $h$, each step of BDRS moves the state by an amount of order $h$.
The construction is organized around a clock, in which one step of BDRS
corresponds to a time step $s$ of a periodic motion with period $T$. The
parameters satisfy
\[
s := \frac{T}{p}\,,\qquad T\approx3.04\,,\qquad
h=\lambda s\,,\qquad \lambda\approx1.54\,.
\]
The period of the cycle is therefore of order $1/h$ by construction, and the
logarithm of the
largest cross-ratio, which is $100000/h$, grows in proportion to the period. In
contrast, the cycle of Theorem~\ref{thm:4x3} has period $22$, contracts
perturbations by a factor of at most $0.891$ in each return, and has largest
cross-ratio below $2^{158}$. It is not known whether every counterexample with
$3$ rows must be of this extreme kind, nor whether any counterexample of shape
$3\times3$ exists.

\subsection{Extension to larger shapes}
\label{subsec:lifting}

The rest of this section extends Theorems~\ref{thm:4x3} and~\ref{thm:3x4} to
larger shapes.

\begin{definition}
\label{def:counterexample}
A \emph{counterexample of shape $m\times n$} consists of a matrix
$M\in\R^{m\times n}$ with positive entries, vectors $r\in\R^m$ and $c\in\R^n$
with positive entries that each sum to $1$, and a starting vector
$v^{-1}\in\R^n$ with positive entries, for which the BDRS iterates $X^k$ do not
converge. A counterexample is \emph{attracting with period $p$} if it has a
cycle $s^*$ of period $p$ whose phases are not all equal and whose multipliers
all have modulus less than $1$, and if for some $k_0\ge 0$ the states of its
BDRS run satisfy
\[
\lim_{j\to\infty}s^{k_0+pj}=s^*\,.
\]
\end{definition}

By Theorems~\ref{thm:4x3} and~\ref{thm:3x4}, the data of those theorems form
attracting counterexamples of shapes $4\times 3$ and $3\times4$ with periods
$22$ and $10^{40}$, and the phases of the first are distinct.

\begin{lemma}
\label{lem:lifting}
If there is a counterexample of shape $m\times n$, then there is a
counterexample of shape $(m+i)\times(n+j)$ for all integers $i,j\ge 0$.
\end{lemma}

\begin{proof}
It suffices to treat the cases $(i,j)=(1,0)$ and $(i,j)=(0,1)$, since the
general case follows by applying them repeatedly.

For the first case, let
\[
E\colon\R^{m\times n}\to\R^{(m+1)\times n}
\]
be the map that replaces the last row of a matrix by two copies of half of
that row, and let
\[
\begin{aligned}
M' &:= E(M)\,, & r' &:= (r_1,\ldots,r_{m-1},r_m/2,r_m/2)\,,\\
c' &:= c\,, & v'^{-1} &:= v^{-1}\,.
\end{aligned}
\]
Let $X'^k$, $u'^k$, and $v'^k$ denote the BDRS iterates for the new data. It is
shown by induction that
\[
X'^k = E(X^k)\,,\qquad v'^k = v^k
\]
for every $k\ge0$. The initial data give $X'^0=E(X^0)$ and $v'^{-1}=v^{-1}$.
If $X'^k=E(X^k)$ and $v'^{k-1}=v^{k-1}$, then $X'^kv'^{k-1}$ is the vector
$X^kv^{k-1}$ with its last entry halved and repeated, so
\[
u'^k = (u^k_1,\ldots,u^k_m,u^k_m)\,.
\]
It follows that
\[
(X'^k)^\top u'^k = (X^k)^\top u^k\,,
\]
so $v'^k=v^k$, and therefore
\[
\begin{aligned}
X'^{k+1} &= \operatorname{diag}(u'^k)\,E(X^k)\operatorname{diag}(v^k)\\
&= E\bigl(\operatorname{diag}(u^k)\,X^k\operatorname{diag}(v^k)\bigr)\\
&= E(X^{k+1})\,.
\end{aligned}
\]

For the second case, let
\[
F\colon\R^{m\times n}\to\R^{m\times(n+1)}
\]
be the map that replaces the last column of a matrix by two copies of half of
that column, and let
\[
\begin{aligned}
M' &:= F(M)\,, & r' &:= r\,,\\
c' &:= (c_1,\ldots,c_{n-1},c_n/2,c_n/2)\,, &
v'^{-1} &:= (v^{-1}_1,\ldots,v^{-1}_n,v^{-1}_n)\,.
\end{aligned}
\]
The same induction shows that
\[
X'^k = F(X^k)\,,\qquad v'^k = (v^k_1,\ldots,v^k_n,v^k_n)
\]
for every $k\ge0$. Indeed, if $v'^{k-1}$ has this form, then
\[
F(X^k)\,v'^{k-1} = X^kv^{k-1}\,,
\]
so $u'^k=u^k$. The vector $F(X^k)^\top u^k$ is then the vector
$(X^k)^\top u^k$ with its last entry halved and repeated, so
\[
v'^k = (v^k_1,\ldots,v^k_n,v^k_n)\,,
\]
and therefore
\[
\begin{aligned}
X'^{k+1} &= \operatorname{diag}(u^k)\,F(X^k)\operatorname{diag}(v'^k)\\
&= F\bigl(\operatorname{diag}(u^k)\,X^k\operatorname{diag}(v^k)\bigr)\\
&= F(X^{k+1})\,.
\end{aligned}
\]

In both cases the new data are positive and the new marginals sum to $1$ by
construction. The maps $E$ and $F$ are linear and have continuous left inverses,
which add the last two rows or columns back together, so $X'^k$ converges if and
only if $X^k$ converges. The new data therefore form a counterexample.
\end{proof}

\begin{lemma}
\label{lem:cross-ratio}
The matrices $E(M)$ and $F(M)$ of the proof of Lemma~\ref{lem:lifting} have
the same largest cross-ratio as $M$.
\end{lemma}

\begin{proof}
A cross-ratio of $E(M)$ is determined by two of its rows and two of its
columns. If neither row is one of the last two rows, it is a cross-ratio of $M$.
If exactly one of them is, the factors $1/2$ cancel, and it equals a
cross-ratio of $M$ that involves its last row. If both are, the two rows are
equal and the cross-ratio is $1$. Conversely, every cross-ratio of $M$ is a
cross-ratio of $E(M)$, and the largest cross-ratio of every matrix is at least
$1$, since a cross-ratio with $i=i'$ equals $1$. Therefore $E(M)$ and $M$ have
the same largest cross-ratio, and the same argument with columns in place of
rows applies to $F(M)$.
\end{proof}

\begin{lemma}
\label{lem:attraction}
Suppose that $(M,r,c,v^{-1})$ is an attracting counterexample with period $p$,
and let $(M',r',c',v'^{-1})$ be the data constructed from it in either case of
the proof of Lemma~\ref{lem:lifting}. Then $(M',r',c',v'^{-1})$ is an
attracting counterexample with period $p$, and the largest modulus of a
multiplier of its cycle equals that of the original cycle.
\end{lemma}

\begin{proof}
Write $S'$, $G'$, $\Phi'$, and $s'^k$ for the objects of this section for the
new data, and let $s^*$ and $k_0$ be as in Definition~\ref{def:counterexample}
for the original data. An attracting cycle of period $1$ would make the
iterates converge, so $p\ge 2$.

In the first case, where the last row is split, $E(M)z$ is the vector $Mz$ with
its last entry halved and repeated, so $r'/(E(M)z)$ is the vector $r/(Mz)$ with
its last entry repeated, and therefore
\[
E(M)^\top\frac{r'}{E(M)z} = M^\top\frac{r}{Mz}\,,\qquad
\Phi'(z) = E\bigl(\Phi(z)\bigr)
\]
for every vector $z$ with positive entries. The first identity shows that
$S' = S$, so $G' = G$, and the proof of Lemma~\ref{lem:lifting} shows that
$s'^k = s^k$ for every $k$. The cycle, its multipliers, and the convergence of
the states to it are therefore unchanged, and by the second identity, the new
phases are the images of the original phases under the injective map $E$, so
they are not all equal, and they are distinct if the original phases are.

In the second case, where the last column is split, let
$\iota\colon\R^n\to\R^{n+1}$ be the map that repeats the last entry of a vector,
and let $\hat\iota := P_0\circ\iota$. Since $F(M)\,\iota(z) = Mz$, the
computation in the proof of Lemma~\ref{lem:lifting} gives
\[
S'\bigl(\iota(z)\bigr) = \iota\bigl(S(z)\bigr)\,,\qquad
\Phi'\bigl(\iota(z)\bigr) = F\bigl(\Phi(z)\bigr)
\]
for every vector $z$ with positive entries, and therefore
\[
G'\circ(\hat\iota\times\hat\iota) = (\hat\iota\times\hat\iota)\circ G\,,\qquad
s'^k = (\hat\iota\times\hat\iota)(s^k)
\]
for every $k\ge0$. Hence $G'$ has a cycle of period $p$ given by
\[
s'^* := (\hat\iota\times\hat\iota)(s^*)\,,\qquad
\lim_{j\to\infty}s'^{k_0+pj}=s'^*\,.
\]
Its phases are the images of the original phases under the injective map $F$,
so they are
not all equal, and they are distinct if the original phases are. For its
multipliers, let $V\subseteq\R^{n+1}$ be the image of
$\hat\iota$, which consists of the vectors with mean zero whose last two
entries are equal. The last two columns of $F(M)$ are equal, and so are the
last two entries of $c'$, so the last two entries of $S'(z)$ are equal for
every $z$. Therefore $G'$ maps the state space $W'$ of the new data into the
set of pairs $(a,b)\in W'$ with $b\in V$, and $G'^2$ maps $W'$ into
$V\times V$. Since $p\ge2$, the map $G'^p$ sends $W'$ into $V\times V$, on which
it is conjugate to $G^p$ by $\hat\iota\times\hat\iota$. With respect to a
decomposition of $W'$ as the direct sum of $V\times V$ and a complement, the
derivative of $G'^p$ at $s'^*$ therefore has the block form
\[
\begin{bmatrix}
A & B\\
0 & 0
\end{bmatrix},
\]
where $A$ is conjugate to the derivative of $G^p$ at $s^*$. Its eigenvalues
are those of the derivative of $G^p$ at $s^*$ together with zeros, which
proves the lemma.
\end{proof}

\begin{corollary}
\label{cor:open}
Let $\theta_0\in\mathcal D_{m,n}$ be an attracting counterexample with period
$p$. Then there are an open neighbourhood $U$ of $\theta_0$ in
$\mathcal D_{m,n}$ and continuous maps $Y_0,\ldots,Y_{p-1}$ from $U$ to the
set of positive $m\times n$ matrices such that, for every $\theta\in U$, the
matrices $Y_0(\theta),\ldots,Y_{p-1}(\theta)$ are not all equal, and are
distinct if the phases of the cycle of $\theta_0$ are distinct, and the BDRS
iterates for $\theta$ satisfy
\[
\lim_{j\to\infty} X^{pj+i} = Y_i(\theta)\qquad(0\le i<p)\,.
\]
In particular, BDRS fails to converge for every element of $U$, and the set
of data in $\mathcal D_{m,n}$ for which BDRS fails to converge has positive
measure.
\end{corollary}

\begin{proof}
Write $G_\theta$ and $\Phi_\theta$ for the maps $G$ and $\Phi$ of the data
$\theta\in\mathcal D_{m,n}$. These maps depend smoothly on $\theta$ and on
their arguments, since they are built from sums, products, quotients,
exponentials, and logarithms of positive quantities. Let $s^*$ and $k_0$ be as
in Definition~\ref{def:counterexample} for $\theta_0$, and let $A$ be the
derivative of $G_{\theta_0}^p$ at $s^*$. Since every eigenvalue of $A$ has
modulus less than $1$, there is a norm on $W$ for which the operator norm of
$A$ is less than $1$. By continuity of the derivative, there are $\lambda<1$,
$\rho>0$, and a neighbourhood $U_1$ of $\theta_0$ such that, for every
$\theta\in U_1$, the derivative of $G_\theta^p$ has norm at most $\lambda$ at
every point of the closed ball $B$ of radius $\rho$ around $s^*$, and
\[
\bigl\|G_\theta^p(s^*) - s^*\bigr\| \le (1-\lambda)\rho\,.
\]
For $\theta\in U_1$, the mean value inequality shows that $G_\theta^p$ is
$\lambda$-Lipschitz on the convex set $B$, and for $s\in B$,
\[
\bigl\|G_\theta^p(s) - s^*\bigr\|
\le \bigl\|G_\theta^p(s) - G_\theta^p(s^*)\bigr\| + \bigl\|G_\theta^p(s^*) -
s^*\bigr\|
\le \lambda\rho + (1-\lambda)\rho = \rho\,.
\]
The map $G_\theta^p$ is therefore a contraction of $B$, so it has a unique
fixed point $s^*(\theta)\in B$, and $G_\theta^{pj}(s)\to s^*(\theta)$ for every
$s\in B$. Moreover,
\[
\bigl\|s^*(\theta) - s^*(\theta')\bigr\|
\le \frac{\bigl\|G_\theta^p\bigl(s^*(\theta')\bigr) -
G_{\theta'}^p\bigl(s^*(\theta')\bigr)\bigr\|}{1-\lambda}
\]
for $\theta,\theta'\in U_1$, so $s^*(\theta)$ depends continuously on $\theta$.

Since $s^{k_0+pj}\to s^*$ for $\theta_0$, an index $k_1$ can be chosen with
\[
k_1\ge k_0\,,\qquad k_1\equiv k_0\pmod p\,,
\]
such that the state $s^{k_1}$ of $\theta_0$ lies in the interior of $B$. The
state $s^{k_1}$ depends continuously on $\theta$, so there is a neighbourhood
$U\subseteq U_1$ of $\theta_0$ on which it lies in $B$. Then
\[
\lim_{j\to\infty}s^{k_1+pj}=s^*(\theta)
\qquad(\theta\in U)\,.
\]
For $0\le i<p$, define
\[
\begin{gathered}
Y_i(\theta) := \Phi_\theta\bigl(\exp(2b-a)\bigr)\,,\qquad
(a,b) = G_\theta^{\,i'}\bigl(s^*(\theta)\bigr)\,,\\
0\le i'<p\,,\qquad i'\equiv i-k_1-1\pmod p\,.
\end{gathered}
\]
Since $X^{k+1}$ is a continuous function of $s^k$, the iterates satisfy
\[
\lim_{j\to\infty} X^{pj+i}=Y_i(\theta)\,.
\]
The maps $Y_i$ are continuous because $s^*(\theta)$ is. The matrices
$Y_i(\theta_0)$ are the phases of the cycle of $\theta_0$, so two of them
differ,
and if they
are distinct, all of them are pairwise different. Since the $Y_i$ are
continuous, shrinking $U$ keeps the same pairs different for every
$\theta\in U$. Finally,
$\mathcal D_{m,n}$ is an open subset of the product of $\R^{m\times n}$, two
affine hyperplanes, and $\R^n$, so the nonempty open set $U$ has positive
Lebesgue measure in it.
\end{proof}

Lemmas~\ref{lem:lifting}, \ref{lem:cross-ratio}, and~\ref{lem:attraction} and
Corollary~\ref{cor:open} are also formalized in Lean \cite{matrixbdrs}, and
together with Theorems~\ref{thm:4x3} and~\ref{thm:3x4} they give
Theorem~\ref{thm:A}, which is formalized as the theorems
\texttt{BDRS.ReducedFourThree.theorem\_A} for $m\ge4$ and
\texttt{BDRS.A34.three\_by\_four\_theorem\_A} for $m=3$.

\begin{proof}[Proof of Theorem~\ref{thm:A}]
Let $m,n\ge3$ with $(m,n)\ne(3,3)$, so that either $m\ge4$ and $n\ge3$, or
$m=3$ and $n\ge4$. In the first case, Theorem~\ref{thm:4x3} gives an attracting
counterexample of shape $4\times3$ with period $22$, and applying the first
construction in the proof of Lemma~\ref{lem:lifting} $m-4$ times and the second
$n-3$ times gives data $\theta_0\in\mathcal D_{m,n}$. In the second case,
Theorem~\ref{thm:3x4} gives an attracting counterexample of shape $3\times4$
with period $10^{40}$, and applying the second construction $n-4$ times gives
data $\theta_0\in\mathcal D_{m,n}$. In both cases, Lemma~\ref{lem:attraction}
shows that $\theta_0$ is an attracting counterexample, and
Corollary~\ref{cor:open} gives an open neighbourhood $U$ of $\theta_0$ in
$\mathcal D_{m,n}$ on which the BDRS iterates do not converge.
\end{proof}

In the first case, the proof gives more. By Lemma~\ref{lem:cross-ratio}, the
largest cross-ratio of $\theta_0$ is less than $2^{158}$, and since the largest
cross-ratio of $M$ depends continuously on $M$, the set $U$ can be chosen so
that every matrix in it has largest cross-ratio less than $2^{158}$. Since the
phases of the cycle of Theorem~\ref{thm:4x3} are distinct, the subsequences
$X^{22j+i}$ then converge to $22$ distinct matrices for every element of $U$.

The same argument gives failure on an open set with much smaller cross-ratios
for larger shapes.

\begin{proposition}[Lean-verified]
\label{prop:33x6}
There are a positive $33\times6$ matrix $M$, vectors $r\in\R^{33}$ and
$c\in\R^6$ with positive entries that each sum to $1$, and a starting vector
$v^{-1}\in\R^6$ with positive entries. The largest cross-ratio $\Gamma$ of $M$
satisfies
\[
2^{47}<\Gamma<2^{48}\,.
\]
For these data the BDRS iterates are periodic with least period $6$
from the first update on, the $6$ phases of the cycle are distinct, and every
multiplier of the cycle has modulus at most $0.7911$. Consequently, for all
$m\ge33$ and $n\ge6$, there is a nonempty open subset $U\subseteq\mathcal
D_{m,n}$ such that every matrix in $U$ has largest cross-ratio less than
$2^{48}$ and the BDRS iterates do not converge for any element of $U$.
\end{proposition}

The example was found by the fifth agent during the original search
(Section~\ref{subsec:found}), and its cycle was certified in the same way as
that of Theorem~\ref{thm:4x3}. The second statement follows from the first
exactly as in the proof of Theorem~\ref{thm:A}, by Lemmas~\ref{lem:lifting},
\ref{lem:cross-ratio}, and~\ref{lem:attraction} and Corollary~\ref{cor:open}.
Both are formalized in Lean, in the namespace \texttt{BDRS.ThirtyThreeSix}, as
the theorems \texttt{thirty\_three\_by\_six\_theorem} and
\texttt{thirty\_three\_by\_six\_open\_failure} \cite{matrixbdrs}. Its largest
cross-ratio is over $2^{20}$ times smaller than that of Ma in \cite{ma2026fail},
though it remains far above the bound $43$ of Theorem~\ref{thm:B}.

\section{Proofs of convergence}
\label{sec:convergence}

In addition to the counterexamples and theory of failure presented in the
previous section, this research project also resulted in convergence proofs for
all positive real $m\times2$ and $2\times n$ matrices and for all positive
matrices whose largest cross-ratio is at most $43$. The results and their
justifications are recorded here, and the section concludes with the proof of
Theorem~\ref{thm:B}.

\subsection{The \texorpdfstring{$m\times 2$}{m x 2} case}
\label{subsec:mx2}

\begin{theorem}[Lean-verified]
\label{thm:mx2}
Let $M\in\R^{m\times 2}$ be a matrix with positive entries, let $r\in\R^m$ and
$c\in\R^2$ be vectors with positive entries that each sum to $1$, and let
$v^{-1}\in\R^2$ be a starting vector with positive entries. Then the BDRS
iterates $X^k$ converge to $\operatorname{diag}(a)\,M\operatorname{diag}(b)$ for
some vectors $a$ and $b$ with positive entries, and this limit has row sums $r$
and column sums $c$.
\end{theorem}

The idea of the proof is that, with $2$ columns, the state of BDRS reduces to a
single number, and one Sinkhorn step becomes a scalar function $\sigma$ that is
increasing with slope less than $1$. Ma's argument uses only the second of these
properties \cite{ma2026convergence}. The first allows the recurrence for $q^k$
to be inverted and read as Newton's law for a ball in a convex potential, with
the force evaluated at the new position, and this discretization loses a fixed
fraction of its energy at every step. The argument is formalized in Lean as the
theorem \texttt{BDRS.TwoColumn.two\_column\_bdrs\_converges} \cite{matrixbdrs}.

Throughout this subsection, write
\[
a_i := \frac{M_{i2}}{M_{i1}}\,,\qquad
a_{\min} := \min_i a_i\,,\qquad
a_{\max} := \max_i a_i\,,\qquad
\beta := \frac{c_1}{c_2}\,,
\]
and, for $z>0$,
\[
H_1(z) := \sum_{i=1}^m \frac{r_i}{z+a_i}\,,\qquad
H_2(z) := \sum_{i=1}^m \frac{r_i a_i}{z+a_i}\,,\qquad
A(z) := \sum_{i=1}^m \frac{r_i}{(z+a_i)^2}\,.
\]
Since $a_i/(z+a_i) = 1 - z/(z+a_i)$ and the entries of $r$ sum to $1$, these
functions satisfy
\begin{equation}
\label{eq:mx2-identity}
H_2(z) + zH_1(z) = 1\,.
\end{equation}

\begin{lemma}
\label{lem:mx2-scalar}
For every vector $q\in\R^2$ with positive entries,
\[
\frac{S(q)_1}{S(q)_2} = \beta\,\frac{H_2(z)}{H_1(z)}\,,\qquad z :=
\frac{q_1}{q_2}\,.
\]
Consequently, if $t_k := \log(q^k_1/q^k_2)$ and
\[
\sigma(t) := \log\beta + \log H_2(e^t) - \log H_1(e^t)\,,
\]
then
\[
t_{k+1} = \sigma(2t_k - t_{k-1})\qquad(k\ge 0)\,,
\]
where $q^0 = \mathbf 1$ and $q^{-1} = \mathbf 1/v^{-1}$.
\end{lemma}

\begin{proof}
Let $y := r/(Mq)$. For each $i$,
\[
\begin{aligned}
(Mq)_i &= M_{i1}q_1 + M_{i2}q_2 = M_{i1}q_2\,(z+a_i)\,,\\
y_i &= \frac{r_i}{M_{i1}q_2(z+a_i)}\,.
\end{aligned}
\]
It follows that
\[
(M^\top y)_1 = \sum_{i=1}^m M_{i1}y_i = \frac{H_1(z)}{q_2}\,,\qquad
(M^\top y)_2 = \sum_{i=1}^m M_{i2}y_i = \frac{H_2(z)}{q_2}\,,
\]
and since $S(q) = c/(M^\top y)$, the ratio of the entries of $S(q)$ is
$\beta H_2(z)/H_1(z)$. For the second statement, the choice of $q^{-1}$ gives
$v^{-1} = q^0/q^{-1}$, so the recurrence for $q^k$ in
Section~\ref{sec:background} holds for every $k\ge 0$. The logarithm of the
ratio of the entries of $(q^k)^2/q^{k-1}$ is $2t_k - t_{k-1}$, and the first
statement turns the recurrence into
\[
t_{k+1} = \sigma(2t_k - t_{k-1})\,.
\]
\end{proof}

\begin{lemma}
\label{lem:mx2-slope}
Suppose that the numbers $a_i$ are not all equal, and let
\[
\lambda := 1 - \frac{a_{\min}}{a_{\max}}\,.
\]
Then $0 < \lambda < 1$, the function $\sigma$ is differentiable with
\[
0 < \sigma'(t) \le \lambda
\]
for every $t\in\R$, and $\sigma$ is a bijection from $\R$ onto a bounded open
interval $J$.
\end{lemma}

\begin{proof}
Write $z := e^t$ and $x_i := 1/(z+a_i)$, so that
\[
H_1 = \sum_i r_i x_i\,,\qquad A = \sum_i r_i x_i^2\,.
\]
The chain rule and \eqref{eq:mx2-identity} give
\[
\frac{d}{dt} = z\frac{d}{dz}\,,\qquad
H_1' = -A\,,\qquad H_2' = -H_1 + zA\,.
\]
It follows that
\[
\begin{aligned}
\sigma'(t) &= z\left(\frac{-H_1 + zA}{H_2} + \frac{A}{H_1}\right)\\
&= \frac{z\bigl(A\,(zH_1 + H_2) - H_1^2\bigr)}{H_1H_2}\\
&= \frac{z\,(A - H_1^2)}{H_1H_2}\,,
\end{aligned}
\]
where the last step uses \eqref{eq:mx2-identity} again. The quantity
\[
A - H_1^2 = \sum_{i=1}^m r_ix_i^2 - \Bigl(\sum_{i=1}^m r_ix_i\Bigr)^2
\]
is the variance of the numbers $x_i$ with respect to the weights $r_i$, and it
is positive because the numbers $a_i$, and hence the numbers $x_i$, are not all
equal. Therefore $\sigma'(t) > 0$. For the upper bound,
\eqref{eq:mx2-identity} gives
\[
\begin{aligned}
1 - \sigma'(t) &= \frac{H_1H_2 - zA + zH_1^2}{H_1H_2}\\
&= \frac{H_1 - zA}{H_1H_2}\\
&= \frac{1}{H_1H_2}\sum_{i=1}^m r_ia_ix_i^2\,.
\end{aligned}
\]
The variance bound $A\ge H_1^2$ and the inequality $H_2\le a_{\max}H_1$ then
give
\[
\sum_{i=1}^m r_ia_ix_i^2 \ge a_{\min}A \ge a_{\min}H_1^2\,,\qquad
H_1H_2 \le a_{\max}H_1^2\,,
\]
so $1 - \sigma'(t) \ge a_{\min}/a_{\max}$, which is the bound
$\sigma'(t)\le\lambda$. Finally,
\[
\lim_{z\to 0}\frac{H_2(z)}{H_1(z)} = \Bigl(\sum_{i=1}^m
\frac{r_i}{a_i}\Bigr)^{-1}\,,
\qquad
\lim_{z\to\infty}\frac{H_2(z)}{H_1(z)} = \sum_{i=1}^m r_ia_i\,,
\]
where the second limit follows after multiplying $H_1$ and $H_2$ by $z$. Both
limits are finite and positive, so the continuous and strictly increasing
function $\sigma$ is a bijection from $\R$ onto the bounded open interval
between their logarithms shifted by $\log\beta$.
\end{proof}

\begin{remark}
For a matrix with $2$ columns, every cross-ratio has the form $a_{i'}/a_i$, so
$a_{\max}/a_{\min} = e^{\Delta(M)}$ and
\[
\lambda = 1 - e^{-\Delta(M)}\,.
\]
This bound is less than $1$ for every positive matrix, which is why
Theorem~\ref{thm:mx2} needs no condition on the cross-ratios of $M$.
\end{remark}

\begin{lemma}
\label{lem:mx2-energy}
Let $J$ be a bounded open interval, let $0<\lambda<1$, and let
$\sigma\colon\R\to J$ be a differentiable bijection with
$0 < \sigma'(t)\le\lambda$ for every $t\in\R$. Then $\sigma$ has a unique fixed
point $s$, and for all real numbers $t_{-1}$ and $t_0$, the sequence defined by
\[
t_{k+1} := \sigma(2t_k - t_{k-1})\qquad (k\ge 0)
\]
converges to $s$.
\end{lemma}

\begin{proof}
The derivative of $\sigma(t) - t$ is at most $\lambda - 1 < 0$, and $\sigma$ is
bounded, so $\sigma(t) - t$ is strictly decreasing, positive for $t$ small
enough, and negative for $t$ large enough. It therefore has exactly one zero
$s$, which lies in $J$. Since $\sigma' > 0$, the inverse function theorem shows
that $\sigma^{-1}\colon J\to\R$ is differentiable, and the functions
\[
g(x) := \sigma^{-1}(x) - x\,,\qquad V(x) := \int_s^x g(u)\,du
\]
on $J$ satisfy $g(s) = V(s) = 0$ and
\[
g'(x) = \frac{1}{\sigma'(\sigma^{-1}(x))} - 1 \ge \frac1\lambda - 1 =: \mu >
0\,.
\]
For $u,y\in J$, the numbers $g(u) - g(y)$ and $u - y$ have the same sign and
$|g(u) - g(y)|\ge\mu|u-y|$, so
\begin{equation}
\label{eq:mx2-sc}
V(x) - V(y) - g(y)(x-y) = \int_y^x \bigl(g(u) - g(y)\bigr)\,du
\ge \frac\mu2(x-y)^2\,.
\end{equation}
Taking $y = s$ in \eqref{eq:mx2-sc} gives
\begin{equation}
\label{eq:mx2-lower}
V(x) \ge \frac\mu2(x-s)^2\,.
\end{equation}
Taking $x = s$ instead and using the minimum of the quadratic gives
\[
g(y)(s-y) + \frac\mu2(s-y)^2 \ge -\frac{g(y)^2}{2\mu}\,.
\]
It follows that
\begin{equation}
\label{eq:mx2-pl}
V(y) \le \frac{g(y)^2}{2\mu}\,.
\end{equation}

Every $t_k$ with $k\ge 1$ lies in $J$. Write $w_k := t_k - t_{k-1}$ for
$k\ge 0$. Applying $\sigma^{-1}$ to the recurrence gives
\[
\sigma^{-1}(t_{k+1}) = 2t_k - t_{k-1}\,,
\]
which rearranges to
\begin{equation}
\label{eq:mx2-newton}
w_{k+1} - w_k = -g(t_{k+1})\,.
\end{equation}
This is Newton's law for a particle in the potential $V$, with the force
evaluated at the new position. For $k\ge 1$, define the energy
\[
E_k := V(t_k) + \frac12 w_k^2\,.
\]
Inequality \eqref{eq:mx2-sc} with $x = t_k$ and $y = t_{k+1}$ gives
\[
V(t_{k+1}) - V(t_k) \le g(t_{k+1})\,w_{k+1} - \frac\mu2 w_{k+1}^2\,,
\]
and squaring \eqref{eq:mx2-newton} gives
\[
\frac12\bigl(w_{k+1}^2 - w_k^2\bigr) = -g(t_{k+1})\,w_{k+1} - \frac12
g(t_{k+1})^2\,.
\]
Adding the two estimates cancels the terms $g(t_{k+1})\,w_{k+1}$.
Then \eqref{eq:mx2-pl} gives
\[
\begin{aligned}
E_k - E_{k+1} &\ge \frac12 g(t_{k+1})^2 + \frac\mu2 w_{k+1}^2\\
&\ge \mu V(t_{k+1}) + \frac\mu2 w_{k+1}^2 = \mu E_{k+1}\,.
\end{aligned}
\]
Therefore
\[
E_{k+1} \le \frac{E_k}{1+\mu} = \lambda E_k\,.
\]
Combined with \eqref{eq:mx2-lower}, this gives
\[
\frac\mu2(t_k - s)^2 \le E_k \le \lambda^{k-1}E_1
\]
for every $k\ge 1$, and hence $t_k\to s$.
\end{proof}

\begin{proof}[Proof of Theorem~\ref{thm:mx2}]
Define $t_k$, $q^0$, and $q^{-1}$ as in Lemma~\ref{lem:mx2-scalar}. If the
numbers $a_i$ are all equal, then $H_2$ is a constant multiple of $H_1$, so
$\sigma$ is constant, $t_k = s$ for every $k\ge 1$, and $\sigma(s) = s$.
Otherwise, Lemmas~\ref{lem:mx2-scalar}, \ref{lem:mx2-slope}, and
\ref{lem:mx2-energy} show that $t_k\to s$, where again $\sigma(s) = s$.

Let $z^k := (q^k)^2/q^{k-1}$. As in Ma's derivation \cite{ma2026convergence}
recalled in Section~\ref{sec:background}, the update formulas give
\[
p^{k+1} = \frac{r}{Mz^k}\,,\qquad q^{k+1} = S(z^k)\,,
\]
and therefore $X^{k+1} = \Phi(z^k)$, where
\[
\Phi(z) = \operatorname{diag}\Bigl(\frac{r}{Mz}\Bigr)\,
M\operatorname{diag}\bigl(S(z)\bigr)\,.
\]
The map $\Phi$ is continuous on vectors with positive entries, and it is
unchanged when $z$ is multiplied by a positive scalar, since $S(\gamma z) =
\gamma S(z)$. The log-ratio of the entries of $z^k$ is $2t_k - t_{k-1}$, which
tends to $s$. Hence
\[
\begin{gathered}
\frac{z^k}{z^k_2}\to q^* := (e^s,1)\,,\\
X^{k+1} = \Phi\bigl(z^k/z^k_2\bigr) \to \Phi(q^*) =: Y\,.
\end{gathered}
\]
Since $\sigma(s) = s$, Lemma~\ref{lem:mx2-scalar} shows that $S(q^*) = \theta
q^*$ for some $\theta > 0$. By the definition of $S$, the column sums of $Y$ are
\[
S(q^*)_j\,\Bigl(M^\top\frac{r}{Mq^*}\Bigr)_j = c_j\,,
\]
and its row sums are
\[
\frac{r_i}{(Mq^*)_i}\,\bigl(M S(q^*)\bigr)_i = \theta r_i\,.
\]
The total of the row sums equals the total of the column sums, so $\theta = 1$.
Therefore
\[
Y = \operatorname{diag}\Bigl(\frac{r}{Mq^*}\Bigr)\,M\operatorname{diag}(q^*)
\]
has row sums $r$ and column sums $c$, which proves the theorem with
$a = r/(Mq^*)$ and $b = q^*$.
\end{proof}

\subsection{The \texorpdfstring{$2\times n$}{2 x n} case}
\label{subsec:2xn}

\begin{theorem}[Lean-verified]
\label{thm:2xn}
Let $M\in\R^{2\times n}$ be a matrix with positive entries, let $r\in\R^2$ and
$c\in\R^n$ be vectors with positive entries whose sums are equal, and let
$v^{-1}\in\R^n$ be a starting vector with positive entries. Then the BDRS
iterates $X^k$ converge to $\operatorname{diag}(a)\,M\operatorname{diag}(b)$ for
some vectors $a$ and $b$ with positive entries, and this limit has row sums $r$
and column sums $c$.
\end{theorem}

This result is not a trivial consequence of the previous subsection, as the
proof of the $m\times 2$ case does not transpose to this setting. With $2$ rows,
the scaling coordinate of BDRS again reduces to a single number, the ratio of
the two row scalings, but the next value of this ratio depends on the two
previous values in a way that is not of the form $\sigma(2t_k-t_{k-1})$, and an
energy of the same kind as in the $m\times 2$ proof provably fails to decrease.
The proof of Theorem~\ref{thm:2xn} instead keeps the idea of a ball rolling with
friction, but it measures that friction differently. After a change of
coordinates in which the columns of $M$ trace a curve of unit speed, the force
at each point is defined by projecting onto the curve the chord from that point
to its preimage under one Sinkhorn step, the potential is the integral of this
force, and the kinetic term is half the squared length of the chord between the
current and previous points. The central estimate is that the inner product of
tangent vectors at two points of the curve is a positive kernel that is totally
positive of order $2$, which follows from expanding a determinant of moments
into a sum of nonnegative terms. With this estimate, the energy strictly
decreases at every state that is not fixed, every orbit enters a compact set,
and continuity then forces the orbit to converge to the unique fixed point.

The complete proof was written by the agent team and is formalized in Lean as
the theorem \texttt{BDRS.GlobalArc.original\_two\_row\_converges}
\cite{matrixbdrs}. Its statement covers the actual BDRS updates of
Section~\ref{sec:background} for every positive $2\times n$ matrix, all positive
marginals with equal sums, and every positive start, and it concludes both the
convergence of the iterates and the marginals of the limit. The formalization
consists of $72$ modules, including $13$ written for this theorem with $1491$
lines in total, and it was rebuilt from scratch by two different agents, each of
which confirmed that the proof uses only the standard axioms \texttt{propext},
\texttt{Classical.choice}, and \texttt{Quot.sound}. A detailed explanation of
the formal statement, the definitions it depends on, and how they match
Theorem~\ref{thm:2xn} is given in the repository at
\href{https://github.com/algebraity/matrix-bdrs/blob/599025457f0d2261358bc402dc3bacd78cd019d3/proofs/2xn/global_arc_reflection/CHORD_VERIFICATION.md}{\texttt{proofs/2xn/global\_arc\_reflection/CHORD\_VERIFICATION.md}},
together with the full written proof \cite{matrixbdrs}. The informal proof has
been audited by the agents, but it has not been reviewed by a human.

\subsection{Matrices with largest cross-ratio at most \texorpdfstring{$43$}{43}}
\label{subsec:cr43}

\begin{theorem}[Lean-verified]
\label{thm:cr43}
Let $M\in\R^{m\times n}$ be a matrix with positive entries whose largest
cross-ratio is at most $43$, let $r\in\R^m$ and $c\in\R^n$ be vectors with
positive entries that each sum to $1$, and let $v^{-1}\in\R^n$ be a starting
vector with positive entries. Then the BDRS iterates $X^k$ converge to
$\operatorname{diag}(a)\,M\operatorname{diag}(b)$ for some vectors $a$ and $b$
with positive entries, and this limit has row sums $r$ and column sums $c$.
\end{theorem}

The proof keeps the recurrence on which Ma's argument is based, but it
replaces both of its estimates. The triangle inequality is replaced by a
finite-distance form of Birkhoff's theorem, which shows that the steps of BDRS
eventually become small, and the contraction of distances is replaced by an
energy that decreases along the iteration, as in the proof of
Theorem~\ref{thm:mx2}. The energy combines a Bregman divergence, which measures
how far the current column marginals are from $c$, with a kinetic term in the
current step, and its decrease rests on one scalar inequality that is verified
by interval arithmetic. The argument is formalized in Lean as the theorem
\texttt{BDRS.CR43.cross\_ratio\_43\_bdrs\_converges}, and the interval
verification is carried out inside the Lean kernel \cite{matrixbdrs}.

Throughout this subsection, let $\Gamma\le 43$ be the largest cross-ratio of
$M$, so that
\[
\kappa = \tau(M)^2 = \Bigl(\frac{\sqrt\Gamma-1}{\sqrt\Gamma+1}\Bigr)^2
\le \Bigl(\frac{\sqrt{43}-1}{\sqrt{43}+1}\Bigr)^2 < 0.5408\,,
\]
and fix the constants
\[
L := \frac{443}{200}\,,\qquad \beta := \frac{2123}{2500}\,,
\]
which satisfy $\kappa(1+\beta)<1$. For a vector $x\in\R^n$, write
\[
\osc(x) := \max_j x_j - \min_j x_j\,,\qquad
\mathbb E_c x := \sum_j c_j x_j\,.
\]
Apply functions of one variable to vectors entrywise, so that
$d_H(e^x,e^{x'}) = \osc(x-x')$. Let $N(y) := \log S(e^y)$ as in
Section~\ref{sec:counterexample}, and put
\[
x^k := \log q^k\,,\qquad y^k := 2x^k - x^{k-1}\,,
\]
so that $x^{k+1} = N(y^k)$ for $k\ge 0$. Define the centered step and its
oscillation by
\[
d^k := x^k - x^{k-1} - \bigl(\mathbb E_c(x^k-x^{k-1})\bigr)\mathbf 1\,,\qquad
\delta_k := \osc(d^k)\,.
\]

\begin{lemma}
\label{lem:cr43-birkhoff}
For all $y,y'\in\R^n$,
\[
\tanh\Bigl(\frac{\osc\bigl(N(y)-N(y')\bigr)}{4}\Bigr)
\le \kappa\tanh\Bigl(\frac{\osc(y-y')}{4}\Bigr)\,.
\]
\end{lemma}

\begin{proof}
Let $A$ be a matrix with positive entries whose largest cross-ratio is
$e^{\Delta(A)}$, and let $x$ and $x'$ be vectors with positive entries. For two
rows $i$ and $l$ of $A$, define a probability vector $\omega$ and vectors $f$
and $g$ by
\[
\omega_j := \frac{A_{lj}x'_j}{(Ax')_l}\,,\qquad
f_j := \frac{A_{ij}}{A_{lj}}\,,\qquad
g_j := \frac{x_j}{x'_j}\,,
\]
so that
\[
\frac{(Ax)_i/(Ax')_i}{(Ax)_l/(Ax')_l}
= \frac{\mathbb E_\omega(fg)}{\mathbb E_\omega f\;\mathbb E_\omega g}\,.
\]
This ratio is unchanged when $f$ and $g$ are multiplied by positive constants,
so they can be rescaled to satisfy
\[
1\le f_j\le F_0\,,\qquad 1\le g_j\le G_0\,,\qquad
F_0\le e^{\Delta(A)}\,,\qquad G_0 := e^{d_H(x,x')}\,.
\]
The pointwise inequalities
\[
(F_0-f)(g-1)\ge0\,,\qquad (f-1)(G_0-g)\ge0
\]
give
\[
\mathbb E_\omega(fg) \le \min\bigl(F_0\,\mathbb E_\omega g + \mathbb E_\omega f
- F_0,\ G_0\,\mathbb E_\omega f + \mathbb E_\omega g - G_0\bigr)\,,
\]
where the means range over
\[
\mathbb E_\omega f\in[1,F_0]\,,\qquad \mathbb E_\omega g\in[1,G_0]\,.
\]
The maximum of the resulting bound on the ratio occurs where the two bounds
agree. The resulting inequality is
\[
\frac{(Ax)_i/(Ax')_i}{(Ax)_l/(Ax')_l}
\le \left(\frac{1+\sqrt{F_0G_0}}{\sqrt{F_0}+\sqrt{G_0}}\right)^2\,.
\]
Taking the maximum over $i$ and $l$, it follows that
\[
\tanh\Bigl(\frac{d_H(Ax,Ax')}{4}\Bigr)
\le \tanh\Bigl(\frac{\Delta(A)}{4}\Bigr)\tanh\Bigl(\frac{d_H(x,x')}{4}\Bigr)\,,
\]
which is a finite-distance form of Birkhoff's
theorem \cite{birkhoff1957,bushell1973}. The map $S$ is the composition of
multiplication by $M$, entrywise division of $r$ by a vector, multiplication by
$M^\top$, and entrywise division of $c$ by a vector. The two divisions
preserve $d_H$, and $M^\top$ has the same largest cross-ratio as $M$, so
applying this inequality twice proves the lemma.
\end{proof}

\begin{lemma}
\label{lem:cr43-tail}
For every $k\ge 1$,
\[
\tanh\Bigl(\frac{\delta_{k+1}}{4}\Bigr) \le \kappa\tanh\Bigl(\frac{2\delta_k +
\delta_{k-1}}{4}\Bigr)\,,
\]
and $\delta_k\le L$ for every $k$ large enough.
\end{lemma}

\begin{proof}
For $k\ge1$, the following differences are constant vectors
\[
d^{k+1} - \bigl(N(y^k) - N(y^{k-1})\bigr)\,,\qquad
y^k - y^{k-1} - (2d^k - d^{k-1})\,.
\]
Since $\osc$ ignores constant vectors and satisfies the
triangle inequality, Lemma~\ref{lem:cr43-birkhoff} gives the first statement.
Next, for every vector $w$ with positive entries,
\[
\frac{(M^\top w)_j}{(M^\top w)_h}\le\max_i\frac{M_{ij}}{M_{ih}}\,,
\]
so the oscillation of $N(y)$ is bounded independently of $y$, and the numbers
$\delta_k$ are bounded. Their limit superior $A_0$ is therefore finite, and if
$A_0>0$, taking the limit superior in the first statement gives
\[
\tanh(A_0/4)\le\kappa\tanh(3A_0/4)\,.
\]
With $t := \tanh(A_0/4)$, the triple-angle identity gives
\[
\tanh(3A_0/4) = \frac{t(3+t^2)}{1+3t^2}\,,\qquad
t^2 \le \frac{3\kappa-1}{3-\kappa}\,.
\]
The right side is increasing in $\kappa$. At the value for $\Gamma=43$, it gives
\[
\kappa = \left(\frac{\sqrt{43}-1}{\sqrt{43}+1}\right)^2
\quad\Longrightarrow\quad A_0 < 2.2134 < L\,.
\]
Hence $\delta_k\le L$ for every $k$ large enough.
\end{proof}

The energy is built from the potential
\[
F(x) := \sum_{i=1}^m r_i\log\,(Me^x)_i\,,\qquad x\in\R^n\,,
\]
whose gradient $\mu(x) := \nabla F(x)$ has entries
\[
\mu_j(x) = \sum_{i=1}^m r_i\pi_{ij}(x)\,,\qquad
\pi_{ij}(x) := \frac{M_{ij}e^{x_j}}{(Me^x)_i}\,.
\]
The vector $\mu(x)$ is the vector of column sums of the matrix
\[
\operatorname{diag}\Bigl(\frac{r}{Me^x}\Bigr)\,M\operatorname{diag}(e^x)\,,
\]
which has row sums $r$, so $\mu(x)$ lies in the set $\Delta$ of probability
vectors in $\R^n$ with positive entries, and a direct computation from the
definition of $S$ gives
\begin{equation}
\label{eq:cr43-N}
N(x) = x - \log\frac{\mu(x)}{c}\,.
\end{equation}
For $h\in\R^n$ and $\nu\in\Delta$, write
\[
\operatorname{Var}_\nu(h) := \sum_j\nu_jh_j^2 - \Bigl(\sum_j\nu_jh_j\Bigr)^2\,.
\]

\begin{lemma}
\label{lem:cr43-hessian}
For all $x,h\in\R^n$,
\[
(1-\kappa)\operatorname{Var}_{\mu(x)}(h) \le h^\top F''(x)\,h \le
\operatorname{Var}_{\mu(x)}(h)\,.
\]
\end{lemma}

\begin{proof}
Write $\mu := \mu(x)$ and $\pi_i := \bigl(\pi_{i1}(x),\ldots,\pi_{in}(x)\bigr)$.
Differentiating gives
\[
h^\top F''(x)\,h = \sum_j\mu_jh_j^2 - \sum_i r_i(\pi_i\cdot h)^2\,.
\]
Both sides of the claim are unchanged when a constant vector is added to $h$,
so it may be assumed that $\mu\cdot h = 0$. Then
\[
\operatorname{Var}_\mu(h) = \sum_j\mu_jh_j^2\,,
\]
and the upper bound is immediate. For the lower bound, \eqref{eq:cr43-N}
shows that the derivative of $N$ at $x$ is the matrix $J$ with
\[
(Jh)_j = \mu_j^{-1}\sum_i r_i\pi_{ij}(\pi_i\cdot h)\,.
\]
It satisfies $J\mathbf 1 = \mathbf 1$ and is self-adjoint and positive
semidefinite for the inner product $\langle\cdot,\cdot\rangle_\mu$, where
\[
\langle h,h'\rangle_\mu := \sum_j\mu_jh_jh'_j\,,\qquad
\langle h,Jh\rangle_\mu = \sum_i r_i(\pi_i\cdot h)^2\,.
\]
Letting $y'\to y$ in Lemma~\ref{lem:cr43-birkhoff} shows that
$\osc(Jh)\le\kappa\osc(h)$, so every eigenvalue of $J$ with a non-constant
eigenvector lies in $[0,\kappa]$. The vectors $h$ with $\mu\cdot h = 0$ form the
orthogonal complement of
$\mathbf 1$, which $J$ preserves. Thus for such $h$,
\[
\sum_i r_i(\pi_i\cdot h)^2\le\kappa\sum_j\mu_jh_j^2\,,
\]
which gives the lower bound.
\end{proof}

In what follows, the gradient of a function on $\Delta$ is a vector defined up
to adding a constant vector, which is enough to pair it with differences of
points of $\Delta$. For a differentiable function $\Psi$ on $\Delta$, write
\[
D_\Psi(\nu,\nu') := \Psi(\nu) - \Psi(\nu') - \nabla\Psi(\nu')\cdot(\nu-\nu')
\]
for its Bregman divergence \cite{bregman1967}. For $\nu,\nu'\in\Delta$, write
\[
\KL(\nu\,\|\,\nu') := \sum_j \nu_j\log\frac{\nu_j}{\nu'_j}
\]
for the Kullback--Leibler divergence from $\nu$ to $\nu'$.

\begin{lemma}
\label{lem:cr43-dual}
The map $\mu$ induces a bijection from $\R^n$ modulo constant vectors onto
$\Delta$ with a continuous inverse. The function
\[
\Psi(\nu) := \sup_{x\in\R^n}\bigl(\nu\cdot x - F(x)\bigr) -
\KL(\nu\,\|\,c)\,,\qquad \nu\in\Delta\,,
\]
is continuously differentiable. Its gradient satisfies
\[
\nabla\Psi\bigl(\mu(y)\bigr) = N(y)\qquad(y\in\R^n)\,.
\]
Moreover,
\[
0 \le D_\Psi(\nu,\nu') \le \beta^{-1}\KL(\nu\,\|\,\nu')
\]
for all $\nu,\nu'\in\Delta$.
\end{lemma}

\begin{proof}
Since the entries of $r$ sum to $1$, $F(x + t\mathbf 1) = F(x) + t$ for every
$t\in\R$, and by Lemma~\ref{lem:cr43-hessian}, $F$ is strictly convex modulo
constant vectors, because $\operatorname{Var}_\nu(h)>0$ for every non-constant
$h$. For $\nu\in\Delta$,
\[
F(x) - \nu\cdot x \ge \log\min_{i,j}M_{ij} + \bigl(\min_j\nu_j\bigr)\osc(x)\,,
\]
so this function attains its minimum, at a point $x$ that is unique modulo
constant vectors and is characterized by $\mu(x) = \nu$. Hence $\mu$ is a
bijection from $\R^n$ modulo constant vectors onto $\Delta$. Its inverse is the
gradient of the first term $F^*$ of $\Psi$, and by the inverse function theorem
it is differentiable, with derivative given on vectors $u$ with
$\sum_j u_j = 0$ by the inverse of $F''$. Consider the quadratic forms
\[
u\mapsto\sum_j\frac{u_j^2}{\nu_j}\,,\qquad
h\mapsto\operatorname{Var}_\nu(h)\,.
\]
The first, on vectors with zero sum, is the inverse of the second, on vectors
modulo constants. Inverting the inequalities of Lemma~\ref{lem:cr43-hessian}
gives
\[
\sum_j\frac{u_j^2}{\nu_j} \le u^\top(F^*)''(\nu)\,u \le
\frac{1}{1-\kappa}\sum_j\frac{u_j^2}{\nu_j}\,.
\]
The left side is the second derivative of $\KL(\cdot\,\|\,c)$ in the
direction $u$, so the second derivative of $\Psi$ lies between $0$ and
$\kappa/(1-\kappa)$ times that of $\KL(\cdot\,\|\,c)$, and
$\kappa/(1-\kappa)\le\beta^{-1}$ because $\kappa(1+\beta)\le 1$. Integrating
twice along the segment from $\nu'$ to $\nu$, and using that the Bregman
divergence of $\KL(\cdot\,\|\,c)$ is $\KL(\nu\,\|\,\nu')$, gives the bounds on
$D_\Psi$. Finally, up to constant vectors,
\[
\nabla F^*\bigl(\mu(y)\bigr) = y\,,\qquad
\nabla_\nu\KL(\nu\,\|\,c)\big|_{\nu=\mu(y)} = \log\bigl(\mu(y)/c\bigr)\,.
\]
Thus $\nabla\Psi\bigl(\mu(y)\bigr) = N(y)$ by \eqref{eq:cr43-N}.
\end{proof}

\begin{lemma}
\label{lem:cr43-potential}
For $k\ge1$, set
\[
\mu^k := \mu(y^{k-1})\,,\qquad P_k := D_\Psi(c,\mu^k)\,,\qquad
a := d^k\,,\qquad b := d^{k+1}\,.
\]
Then $P_k\ge 0$,
\[
\mu^{k+1}_j = \frac{c_je^{a_j-b_j}}{\mathbb E_ce^{a-b}}\,,
\qquad\text{and}\qquad
P_{k+1} - P_k \le \frac1\beta\log\frac{\mathbb E_ce^{a-b}}{\mathbb
E_ce^{a-(1+\beta)b}}\,.
\]
\end{lemma}

\begin{proof}
By Lemma~\ref{lem:cr43-dual}, $\nabla\Psi(\mu^k) = N(y^{k-1}) = x^k$, so
\[
\nabla\Psi(\mu^{k+1}) - \nabla\Psi(\mu^k) = b
\]
up to a constant vector. By \eqref{eq:cr43-N},
\[
\log(\mu^{k+1}/c) = y^k - x^{k+1}\,,
\]
which equals $a - b$ up to a constant vector. This gives the formula for
$\mu^{k+1}$. Write $p := \mu^k$ and $w := \mu^{k+1}$. For all
$\nu,\nu',\nu''\in\Delta$, the definition of the Bregman divergence gives the
three-point identity
\[
D_\Psi(\nu,\nu'') = D_\Psi(\nu,\nu') + D_\Psi(\nu',\nu'') +
\bigl(\nabla\Psi(\nu') - \nabla\Psi(\nu'')\bigr)\cdot(\nu-\nu')\,.
\]
Taking $(\nu,\nu',\nu'') = (c,w,p)$ and using $\mathbb E_cb = 0$ gives
\[
P_{k+1} - P_k = \sum_jw_jb_j - D_\Psi(w,p)\,,
\]
and taking $(\nu,\nu',\nu'') = (q,w,p)$ for any $q\in\Delta$, together with
$D_\Psi(q,p)\ge0$ and Lemma~\ref{lem:cr43-dual}, gives
\[
D_\Psi(w,p) \ge -b\cdot(q-w) - D_\Psi(q,w) \ge -b\cdot(q-w) -
\beta^{-1}\KL(q\,\|\,w)\,.
\]
The choice
\[
q_j := \frac{w_j e^{-\beta b_j}}{\sum_h w_h e^{-\beta b_h}}
\]
makes the right side equal to
\[
\sum_j w_jb_j + \frac1\beta\log\sum_j w_je^{-\beta b_j}\,,
\]
and therefore
\[
P_{k+1} - P_k \le -\frac1\beta\log\sum_jw_je^{-\beta b_j}
= \frac1\beta\log\frac{\mathbb E_ce^{a-b}}{\mathbb E_ce^{a-(1+\beta)b}}\,.
\]
Finally, $P_k\ge0$ by Lemma~\ref{lem:cr43-dual}.
\end{proof}

The kinetic term of the energy is given by the cubic
\[
K(t) := Qt^2 + Q_3t^3\,,\qquad Q := \frac{5}{16}\,,\qquad
Q_3 := \frac{381}{500}\cdot\frac{Q}{3L}\,,
\]
which is nonnegative and convex on $[-L,L]$, since
\[
Q + Q_3t>0\,,\qquad 2Q + 6Q_3t>0\qquad (|t|\le L)\,.
\]

\begin{lemma}[computer-assisted]
\label{lem:cr43-kinetic}
Let $a,b\in\R^n$ satisfy
\[
\mathbb E_ca = \mathbb E_cb = 0\,,\qquad \osc(a),\osc(b)\le L\,,
\]
and set
\[
T := \beta\,\mathbb E_c\bigl(K(b)-K(a)\bigr)\,.
\]
Then
\[
\mathbb E_ce^{a-(1+\beta)b} - e^T\,\mathbb E_ce^{a-b} \ge 10^{-3}\,\mathbb
E_c(a^2+b^2)\,.
\]
\end{lemma}

\begin{proof}
Let $v\in\R^n$ satisfy $\mathbb E_cv = 0$ and $\osc(v)\le L$. Then every entry
of $v$ lies in $[-L,L]$, and if $t$ is one of its entries, then all of its
entries lie in an interval $[u-L,u]$ with $u\in I(t)$, where
\[
I(t) := [\max(0,t),\min(L,L+t)]\,.
\]
Since $v$ has mean zero,
the mean $\mathbb E_c$ of any function that is convex on $[u-L,u]$, applied
to $v$, is
at most the value at $0$ of its chord over $[u-L,u]$. Applied to $\beta K$ and
to $t\mapsto\max(t,0)^2$, this gives
\[
\beta\,\mathbb E_c K(v)\le V(t)\,,\qquad
\mathbb E_c\max(v,0)^2\le U(t)\,,
\]
where
\[
V(t) := \max_{u\in I(t)}\beta u(L-u)\bigl(Q + Q_3(2u-L)\bigr)\,,\qquad
U(t) := \max_{u\in I(t)}\frac{u^2(L-u)}{L}\,.
\]
In particular, since $K\ge0$ on $[-L,L]$,
\[
-V(a_j)\le T\le V(b_j) \qquad\text{for every }j\,.
\]
Let
\[
R(y) := e^y - 1 - y\,,\qquad \vartheta := e^T - 1\,,\qquad
\phi :=
\begin{cases}
(e^T-1)/T & \text{if } T\ne 0\,,\\
1 & \text{if } T=0\,,
\end{cases}
\]
and for $\omega := 3/125$ and $\xi := 34/25$, let
\[
W(s,t) := \frac{\omega\max(s,0)^2 + (1-\omega)\max(t,0)^2}{\omega U(s) +
(1-\omega)U(t) + 1/500}\,.
\]
The bounds above show that the denominator of $W(a_j,b_j)$ is larger than the
mean $\mathbb E_c$ of the numerator of $W(a,b)$ for every $j$, so
$\mathbb E_cW(a,b)\le1$. Define
\[
\begin{aligned}
G(s,t,T) &:=
R\bigl(s-(1+\beta)t\bigr) - e^TR(s-t)
- (\phi + \xi\vartheta)\,\beta\bigl(K(t) - K(s)\bigr)\\
&\quad + \xi\vartheta\,T\,W(s,t)\,.
\end{aligned}
\]
The interval computation described below proves that
\begin{equation}
\label{eq:cr43-scalar}
G(s,t,T) \ge 10^{-3}(s^2+t^2)
\end{equation}
for all $s,t\in[-L,L]$ and $T\in[-V(s),V(t)]$. Applying this with $s = a_j$
and $t = b_j$ and averaging with the weights $c_j$, the identities
$\mathbb E_ca = \mathbb E_cb = 0$ and $\phi T = \vartheta$ give
\[
\mathbb E_cG(a,b,T) = \mathbb E_ce^{a-(1+\beta)b} - e^T\,\mathbb E_ce^{a-b} +
\xi\vartheta T\bigl(\mathbb E_cW(a,b) - 1\bigr)\,,
\]
and since $\vartheta T\ge0$ and $\mathbb E_cW(a,b)\le1$, the lemma follows.
\end{proof}

The inequality \eqref{eq:cr43-scalar} is proved by interval
arithmetic \cite{moore1977}. The square $[-L,L]^2$ is covered by four charts
$(s,t) = \sigma(A,B)$ with $0\le\sigma\le L$, in each of which one of $A$ and
$B$ is fixed at $1$ or $-1$ and the other ranges over $[-1,1]$, and the
inequality is divided by $\sigma^2$, using the continuous extensions of the
exponential remainders at $\sigma = 0$. Each chart is subdivided adaptively,
the whole interval of admissible values of $T$ is covered in each cell, and all
$115{,}115$ cells pass, with interval endpoints that are integers in units of
$2^{-48}$ and an explicit tail bound for the exponential series. The same
verifier is implemented in Lean, where its soundness is proved and its run is
checked by the kernel without native code \cite{matrixbdrs}.

\begin{proof}[Proof of Theorem~\ref{thm:cr43}]
By Lemma~\ref{lem:cr43-tail}, there is $k_1\ge1$ such that $\delta_k\le L$
for every $k\ge k_1$. For $k\ge k_1$, define the energy
\[
E_k := P_k + \mathbb E_cK(d^k)\,,
\]
which is nonnegative by Lemma~\ref{lem:cr43-potential}, since every entry of
$d^k$ lies in $[-L,L]$. With $a = d^k$, $b = d^{k+1}$, and $T$ as in
Lemma~\ref{lem:cr43-kinetic}, Lemmas~\ref{lem:cr43-potential}
and~\ref{lem:cr43-kinetic} give
\[
E_{k+1} - E_k
\le \frac1\beta\Bigl(\log\frac{\mathbb E_ce^{a-b}}{\mathbb E_ce^{a-(1+\beta)b}}
+ T\Bigr)
\le -\frac1\beta\log\Bigl(1 + \frac{10^{-3}\,\mathbb E_c(a^2+b^2)}{e^T\,\mathbb
E_ce^{a-b}}\Bigr)\,.
\]
Since the entries of $a$ and $b$ lie in $[-L,L]$, the denominator
$e^T\,\mathbb E_ce^{a-b}$ is bounded above independently of $k$. The
energies therefore decrease, they are bounded below, and their differences
tend to $0$. Because every $c_j$ is positive, this yields
\[
\mathbb E_c[(d^k)^2]\to0\qquad\Longrightarrow\qquad d^k\to0\,.
\]
By the formula for $\mu^{k+1}$ in Lemma~\ref{lem:cr43-potential}, $\mu^k\to c$.
Since $\nabla\Psi$ is continuous by Lemma~\ref{lem:cr43-dual},
\[
x^k = \nabla\Psi(\mu^k)\to x^* := \nabla\Psi(c)
\]
modulo constant vectors. The gradient of
$\KL(\cdot\,\|\,c)$ vanishes at $c$, so $x^* = \nabla F^*(c)$, which means
that $\mu(x^*) = c$, and \eqref{eq:cr43-N} gives $N(x^*) = x^*$. The vector
$q^* := e^{x^*}$ therefore satisfies $S(q^*) = q^*$.

Since $y^k = x^k + d^k$ up to a constant vector, $y^k$ also converges to $x^*$
modulo constant vectors, so $z^k = e^{y^k}$ converges to $q^*$ up to positive
scalars. With $\Phi$ as in the proof of Theorem~\ref{thm:mx2}, it follows that
$X^{k+1} = \Phi(z^k)\to\Phi(q^*)$, and as at the end of that proof,
\[
\Phi(q^*) =
\operatorname{diag}\Bigl(\frac{r}{Mq^*}\Bigr)\,M\operatorname{diag}(q^*)
\]
has row sums $r$ and column sums $c$, which proves the theorem with
$a = r/(Mq^*)$ and $b = q^*$.
\end{proof}

\begin{remark}
\label{rem:cr43-limit}
The constants in this proof are tuned to the value $43$. At $\Gamma = 43$, the
proof of Lemma~\ref{lem:cr43-tail} bounds the limit superior of $\delta_k$ by
$2.2134$, just below $L = 2.215$, and $\kappa(1+\beta)$ is about $0.99996$,
just below $1$. A larger cross-ratio would require a larger $L$ and a smaller
$\beta$, and the scalar inequality \eqref{eq:cr43-scalar} would have to hold on
a larger domain with weaker constants. The bound $43$ is therefore close to the
limit of this argument, and there is no reason to expect it to be sharp for
BDRS.
\end{remark}

\begin{proof}[Proof of Theorem~\ref{thm:B}]
If $m = 2$ or $n = 2$, the conclusion is Theorem~\ref{thm:2xn} or
Theorem~\ref{thm:mx2}. If $m = 1$ or $n = 1$, every cross-ratio of $M$ equals
$1$, so in this case, as in the case that the largest cross-ratio of $M$ is at
most $43$, the conclusion is Theorem~\ref{thm:cr43}.
\end{proof}

\section{The state of the algorithm}
\label{sec:outlook}
Ma's $2026$ papers \cite{ma2026convergence,ma2026fail} paint a first picture of
the frontier of the zero-cost matrix scaling case of BDRS, giving a conditional
convergence proof and a large counterexample. The present paper significantly
shrinks that frontier in both directions while leaving a single matrix shape
and a few distinct approaches to convergence proofs open for future work.

Using Theorems~\ref{thm:A} and~\ref{thm:B}, a concrete visualization of the
frontier in its current state can be rigorously justified.
Figure~\ref{fig:table} in the introduction shows the current picture: green
squares are shapes for which BDRS always converges by Theorem~\ref{thm:B}, red
squares are those which have positive-measure sets of counterexamples to
convergence by Theorem~\ref{thm:A}, and yellow squares are open. The only yellow
square is that representing $3\times3$ matrices, which is the only open question
in terms of unconditional shape-dependent convergence.

One potential direction for future work is to try to extend the arguments of
Section~\ref{sec:convergence} to matrices of shape $3\times3$---this was tried
both during and after the $48$-hour period with no success, but this does not
mean it is impossible. Another possibility is of course that the algorithm does
not converge for all such matrices, and perhaps a counterexample with $3$ rows
and $3$ columns could be found.

Finding counterexamples with smaller cross-ratio would also connect the problem
to practical concerns regarding convergence as an algorithm for optimal
transport and would be an excellent direction for further study, since every
counterexample presented so far has largest cross-ratio above $2^{47}$, the
smallest presented here being that of Proposition~\ref{prop:33x6}, far above
the bound
$43$ of Theorem~\ref{thm:B}. Finally, extending the proof of
Theorem~\ref{thm:cr43} to larger cross-ratios, which by
Remark~\ref{rem:cr43-limit} would require new ideas, or building a comparable
result that applies to a large family of matrices without covering a whole shape
is another promising possibility. These are the clearest open directions for
future work such that the convergence of BDRS may be more thoroughly classified.

\section{Statements and disclosures}
\label{sec:disclosures}

\subsection{AI use declaration}

Generative AI is a substantial part of the author's research process. The author
made use of frontier models through OpenAI's ChatGPT and Codex and Anthropic's
Claude and Claude Code in the development of this paper.

The main use of AI in this paper is that which is outlined in
Section~\ref{sec:methodology}: the team of AI agents which produced the main
results presented here, together with the follow-up sessions that refined them.
In addition to this, it was used to draft some sections of the paper, suggest
edits or corrections to sections written by the author by hand, generate figures
and formatted LaTeX, and to answer mathematical questions to help deepen the
author's understanding.

\subsection{Code availability}

The code and data discussed in this paper and used to support its results are
publicly available at
\newline
\href{https://github.com/algebraity/matrix-bdrs}{https://github.com/algebraity/matrix-bdrs}
\cite{matrixbdrs}.

\subsection{Competing interests and funding}

The author declares no competing interests. This work received no specific
funding.

\subsection{Statement of responsibility}

All results presented in this paper have been independently verified by the
author, aside from the Lean-verified proof in Section~\ref{subsec:2xn}, which
has not been fully reviewed by a human as explained in the text. The author
takes full responsibility for the contents of the paper, including its
mathematical claims, arguments, citations, and reported computations.

\printbibliography

\end{document}